\documentclass[11pt,reqno]{amsart}
\usepackage{graphicx}
\usepackage{float}
\usepackage{mathrsfs}
\usepackage{caption}
\usepackage{subcaption}
\usepackage{enumerate}
\usepackage{array}
\usepackage{mathtools}
\usepackage{array, geometry}
\usepackage{amsmath,amsfonts,amssymb,amsthm,mathrsfs}
\usepackage{hyperref}

\usepackage{url}
\usepackage{pdfpages}
\usepackage{booktabs}
\usepackage{xcolor}
\usepackage{siunitx}
\usepackage[section]{placeins}
\usepackage[utf8]{inputenc}
\newcommand{\wrapeq}[1]{\par\medskip\noindent
  \refstepcounter{equation}%
  \hbox to 0.68\textwidth{\hfil$\displaystyle #1$\hfil(\theequation)}%
  \par\medskip\noindent\ignorespaces}
\newcommand{\wrapeqstar}[1]{\par\medskip\noindent
  \hbox to 0.68\textwidth{\hfil$\displaystyle #1$\hfil}%
  \par\medskip\noindent\ignorespaces}
\usepackage{wrapfig}
\usepackage{amsfonts}
\usepackage{amsthm}
\usepackage{array}
\usepackage{mathtools}
\newtheorem{example}{Example}
\newtheorem{theorem}{Theorem}[section]
\newtheorem{corollary}[theorem]{Corollary}
\newtheorem{lemma}[theorem]{Lemma}

\theoremstyle{definition}

\theoremstyle{remark}

\numberwithin{equation}{section}

\newcommand{\affone}{\textsuperscript{1}}

\begin{document}
	\title{Radius Estimates of Starlike Functions Associated with an Apple-Shaped Domain}
	\author[S. Sivaprasad Kumar]{S. Sivaprasad Kumar\affone}
    \author[Anshika Sharma]{Anshika Sharma\affone}
    \thanks{*Corresponding author. Email: spkumar@dce.ac.in}
	\address{$1,2$ Department of Applied Mathematics, Delhi Technological University, Delhi-110042, India}
	\email{spkumar@dce.ac.in}
	\email{ms.anshikasharma$\_$25phdam02@dtu.ac.in}	

\begin{abstract}
The geometry of the image domain of a Ma–Minda function plays crucial role in determining the analytical and geometric properties of the associated starlike class. This makes the introduction of new classes associated with geometrically distinctive domains a particularly interesting direction in Geometric Function Theory. Motivated by this, we introduce and study a new class of starlike functions, denoted by  \(\mathcal{S}^*_{\mathfrak{a}}\), defined as
\[\mathcal{S}^*_{\mathfrak{a}}\coloneqq
\left\{f \in \mathcal{A}:
\frac{zf'(z)}{f(z)}\prec
\frac{1}{1-\sin z}=:\varphi(z),\;
z \in \mathbb{D}
\right\},\]where the Ma–Minda function $\varphi$ maps the unit disk onto an apple-shaped domain. We establish a structural representation, derive sharp growth and distortion theorems, investigate the geometric properties of the image domain, and obtain inclusion relations and radius estimates.
\end{abstract}
\maketitle
\section{Introduction} 
Let $\mathcal{A}_n$, $n \in \mathbb{N}$, denote the class of analytic 
functions defined on $\mathbb{D}$ whose Taylor series expansion is given by
\[
f(z) = z +\sum_{k=1}^{\infty} a_{n+k}z^{n+k}.
\]
Setting $n = 1$ recovers the familiar class $\mathcal{A} := \mathcal{A}_1,$ and $\mathcal{S}$ represents the subfamily of $\mathcal{A}$ containing univalent functions on $\mathbb{D}$. The  Carath\'{e}odory class $\mathcal{P}$ consists of all 
analytic functions $p:\mathbb{D}\to\mathbb{C}$ satisfying the normalization 
$p(0)=1$ and possessing a power series expansion 
$p(z) = 1 + p_1 z + p_2 z^2 + \cdots$ about the origin, subject to the 
constraint 
$\operatorname{Re}\,p(z) > 0$ for every  $z \in \mathbb{D}.$
Let $g$ and $h$ be analytic in $\mathbb{D}$. We say that $g$ is 
subordinate to $h$, written $g \prec h$, if there exists a Schwarz 
function $w$ (that is, an analytic function on $\mathbb{D}$ 
satisfying $w(0) = 0$ and $|w(z)| \le |z|$ for all 
$z \in \mathbb{D}$) such that $g(z) = h(w(z))$. If, in addition, 
$h$ is univalent in $\mathbb{D}$, then $g \prec h$ if and only if 
$g(0) = h(0)$ and $g(\mathbb{D}) \subset h(\mathbb{D})$.
Ma and Minda \cite{ma1992unified} employed the notion of subordination to bring together a wide range of subclasses of starlike and convex functions under the classes
\begin{equation*}
\mathcal{S}^*(\phi) \coloneqq\left\{f\in \mathcal{A}:\frac{zf'(z)}{f(z)} \prec \phi(z) \right\}\quad \text{and} \quad\mathcal{C}(\phi) \coloneqq\left\{f\in \mathcal{A}:1+\frac{zf''(z)}{f'(z)}\prec \phi(z)\right\},
\end{equation*}
where $\phi$ is analytic and univalent in $\mathbb{D}$, symmetric 
about the real axis,  satisfies $\phi(0)=1$, $\phi'(0)>0$, 
$\operatorname{Re}\,\phi(z)>0$, with $\phi$ mapping $\mathbb{D}$ onto 
a domain that is starlike with respect to $1$. Numerous classical classes follow from 
suitable choices of $\phi$. Two choices of $\phi$ are of particular interest here. First, 
$\phi(z)=(1+Az)/(1+Bz)$, $-1\leq B<A\leq 1$, yields the Janowski 
classes $\mathcal{S}^*[A,B]$ and $\mathcal{C}[A,B]$ \cite{JanowskiAB}, 
which specialize further to $\mathcal{S}^*$ and $\mathcal{C}$ when 
$A=1$, $B=-1$, and to the order-$\alpha$ classes $\mathcal{S}^*(\alpha)$, 
$\mathcal{C}(\alpha)$ \cite{Robertson1936} when $A=1-2\alpha$, $B=-1$, 
$0\leq\alpha<1$. Second, $\phi(z)=((1+z)/(1-z))^{\delta}$, 
$0<\delta\leq 1$, yields the strongly starlike class $\mathcal{SS}^*(\delta)$ 
\cite{Stankiewicz1965}, satisfying $\mathcal{SS}^*(1)=\mathcal{S}^*$.
Consider classes of analytic functions $\mathcal{T}_1$ and 
$\mathcal{T}_2$ such that $\mathcal{T}_1\not\subseteq\mathcal{T}_2$. 
We define the $\mathcal{T}_2$-radius of $\mathcal{T}_1$ as follows:
$$R_{\mathcal{T}_2}(\mathcal{T}_1) := \sup\Big\{ r\in(0,1] :
\dfrac{1}{r}f(rz) \in \mathcal{T}_2 \ \text{for every } f\in\mathcal{T}_1
\Big\}.$$ 
The radius $R_{\mathcal{T}_2}(\mathcal{T}_1)$ represents the largest value such that the normalized dilations of all functions in $\mathcal{T}_1$ belong to $\mathcal{T}_2$ throughout the corresponding disk.
Several Ma–Minda-type starlike classes associated with different geometric domains have been investigated in the literature. These include the lemniscate starlike class \(\mathcal{S}^*_L\), associated with \(\phi(z)=\sqrt{1+z}\), introduced by Sokól and Stankiewicz \cite{sokol1996lemniscateradius}; the exponential starlike class \(\mathcal{S}^*_e\), corresponding to \(\phi(z)=e^z\), studied by Mendiratta \emph{et al.} \cite{mendiratta2015exponentialsubclass}; and the cardioid starlike class \(\mathcal{S}^*_C\), associated with \(\phi(z)=1 + 4z/3 + 2z^2/3\), introduced by Sharma \emph{et al.} \cite{sharma2016starlikecardiodbypolynomial}. Other notable examples include the class associated with \(\phi(z)=z+\sqrt{1+z^2}\), investigated by Raina and Sokól \cite{raina2015some}; the sine-function associated class \(\mathcal{S}^*_s\), corresponding to \(\phi(z)=1+\sin z\), studied by Cho \emph{et al.} \cite{cho2019sinefunctionradius}; and the sigmoid starlike class \(\mathcal{S}^*_{SG}\), associated with \(\phi(z)=2/(1+e^{-z})\), introduced by Goel and Kumar \cite{goel2020certainsigmoid}. Further examples comprise the petal-shaped class associated with \(\phi(z)=1+\sinh^{-1}z\), studied by Arora and Kumar \cite{kumar2020petalstarlike}, and the cardioid-associated class \(\mathcal{S}^*_{\wp}\), corresponding to \(\phi(z)=1+ze^z\), introduced by Kumar and Kamaljeet \cite{kamaljeet2021cardioid}. The strip-associated class corresponding to \(\phi(z)=1+\arctan z\) was also investigated by Kumar and Verma \cite{kumar2025stripsubclass}.\\
\indent  The growing collection of Ma-Minda classes naturally raises
the question of what further insights can be gained by
introducing new Ma-Minda functions. These insights stem
from the geometric constraints that their image domains
impose on the logarithmic derivative $zf'(z)/f(z)$.
Different domain geometries may lead to distinct extremal
behaviours, inclusion relationships and radius estimates.
Thus, introducing a new Ma--Minda function is meaningful
when its geometric features yield interesting analytical
consequences. Motivated by this perspective, we introduce
a new class, $\mathcal{S}^*_{\mathfrak{a}}$, associated
with an apple-shaped domain, and establish corresponding
inclusion relations and radius estimates.
\par
\begin{wrapfigure}{r}{0.29\textwidth}
\centering
\includegraphics[width=\linewidth]{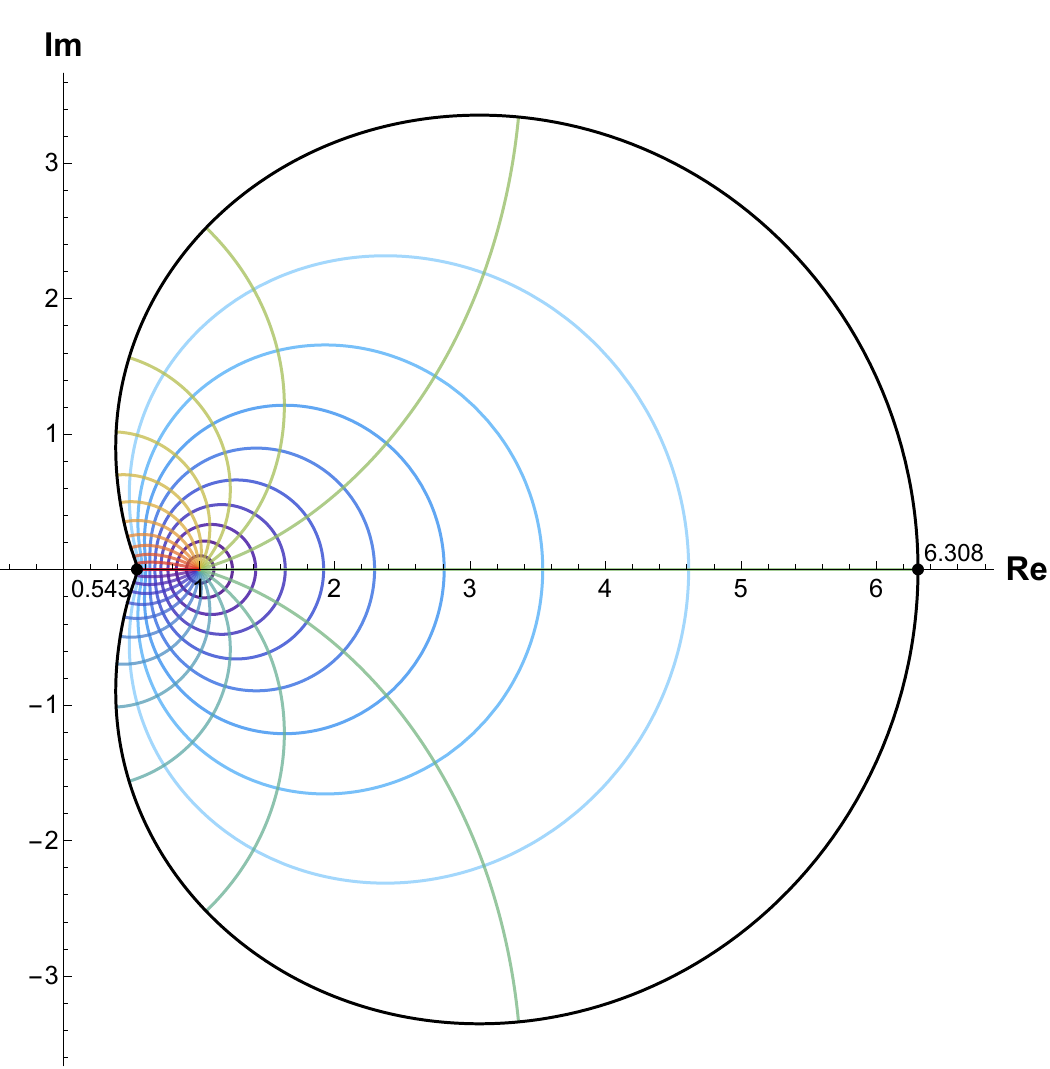}
\caption{$\varphi(\mathbb{D})$.}
\label{fig:appleDomain}
\end{wrapfigure}
\noindent
The class $\mathcal{S}^*_{\mathfrak{a}}$ is defined as:
\wrapeq{%
\mathcal{S}^*_{\mathfrak{a}}\coloneqq
\Bigl\{f\in\mathcal{A}:\frac{zf'(z)}{f(z)}\prec
\frac{1}{1-\sin z}=:\varphi(z)\Bigr\}.}\label{eq: class studied}%
Since $\varphi^{-1}(w)=\sin^{-1}(1-1/w)$, the image domain
$\varphi(\mathbb{D})$ admits the characterization
\wrapeqstar{%
\varphi(\mathbb{D})=\Bigl\{w\in\mathbb{C}\setminus\{0\}:
\Bigl|\sin^{-1}\Bigl(1-\frac{1}{w}\Bigr)\Bigr|<1\Bigr\}.}
A function $f\in\mathcal{S}_{\mathfrak{a}}^*$ if and only if
\wrapeq{%
f(z)=z\exp\left(\int_{0}^{z}\frac{q(t)-1}{t}\,dt\right),}\label{eq:extremal formula}%
for some analytic function $q\prec\varphi$. Setting $q(z)=\varphi(z)$ in
\eqref{eq:extremal formula} yields the extremal function for
$\mathcal{S}^*_{\mathfrak{a}}$, namely
\begin{equation}
    \tilde{\varphi }(z)=z\exp \left(\int_{0}^{z} \frac{\sin t}{t(1-\sin t)}dt \right)=z+z^2+z^3+\frac{17 z^4}{18}+\frac{31z^5}{36}+\frac{1373z^6}{1800}+\cdots.
    \label{eq:extremal apple}
\end{equation} 
As a consequence of \eqref{eq:extremal apple}, several basic properties of the
class $\mathcal{S}^*_{\mathfrak{a}}$ follow.

\begin{theorem}
\label{thm:growth,covering,distortion,rotation and subordination result for apple}
Let $f \in \mathcal{S}_{\mathfrak{a}}^*.$ Then, for $|z| = r < 1,$ the \vspace{1em} following inequalities are valid:\\
   \textnormal{(i)} Growth theorem: $-\tilde{\varphi }(-r) \le |f(z)| \le \tilde{\varphi }(r).$\\[4pt]
   \textnormal{(ii)} Covering theorem: $\{w : |w| \le -\tilde{\varphi }(-1) \approx 0.50969\} \subset f(\mathbb{D}).$\\[4pt]
    \textnormal{(iii)} Rotation theorem: $\displaystyle \left|\arg f(z)/z\right| \le \max_{|z|=r} \arg (\tilde{\varphi }(z)/z).$\\[4pt]
     \textnormal{(iv)} Distortion theorem: $-\tilde{\varphi }'(-r) \le |f'(z)| \le \tilde{\varphi }'(r).$\\[4pt]
    \textnormal{(v)} Subordination theorem: $\displaystyle f(z)/z \prec \tilde{\varphi }(z)/z.$
\end{theorem}
\section{Geometric Properties of the Apple-Shaped Domain}
\noindent In this section, we examine the geometric properties of the function $\varphi(z)=1/(1-\sin z)$ and establish the following sharp bounds using elementary calculus.
\begin{theorem}
    \label{thm:function bounds for apple}
    Let $\varphi(e^{i\theta}) = \varphi_R(\theta) + i\,\varphi_I(\theta),$ where $\varphi_R(\theta)$ and $\varphi_I(\theta)$ are  defined as\\[1pt]
   \begin{align*}
       \varphi_R(\theta)=\dfrac{1-\cosh(\sin \theta )\sin(\cos \theta )}{C},\qquad  
       \varphi_I(\theta)=\dfrac{\cos(\cos \theta )\sinh (\sin \theta )}{C},
   \end{align*}
   where \[ C:=\big(1-\cosh(\sin\theta)\sin(\cos\theta)\big)^2 + \cos^2(\cos\theta)\sinh^2(\sin\theta).\qquad\]
    Then, we obtain the following bounds:\\[4pt]
    \textnormal{(i)} For $|z|= r< 1,$ we have $\kappa \leq \operatorname{Re} \varphi (z) \leq 1/(1-\sin r),$  where 
    \[\kappa:=\dfrac{1-\cosh(c_1r)\sin(c_2r)}{(1-\cosh(c_1r)\sin(c_2r))^2+\cos^2(c_2r)\sinh^2(c_1r)}\]\\
    with $c_1\approx 0.90381$ and $c_2\approx 0.42793.$ Further, $\varphi_{R}(\theta_0) \leq  \operatorname{Re} \varphi (z) \leq 1/(1-\sin 1),$ where $\theta_0\approx 5.15459$ and $\varphi_{R}(\theta_0)\approx 0.38645.$\\[5pt]
        \textnormal{(ii)} $|\operatorname{Im} \varphi (z)| \leq \varphi_I(\theta_1),$ where $\theta_1\approx 0.283029$ and $\varphi_{I}(\theta_1) \approx 3.35334.$\\[5pt]
        \textnormal{(iii)} $|\arg \varphi (z)|=\left|\tan^{-1}(\varphi_I(\theta)/\varphi_R(\theta))\right|\leq \theta_2 \approx 0.40422\,\pi.$\\[5pt]
        \textnormal{(iv)} $\min\limits_{|z|=r} \left|\varphi (z) - 1 \right| \ge \sin r/(1+\sin r)$ and  $\max\limits_{|z|=r} \left| \varphi (z) - 1 \right| \le \sin r/(1-\sin r).$\\[5pt]
       \textnormal{(v)} $|\varphi (z)| \leq \,1/(1-\sin r),$ whenever $|z|=r< 1.$\\[5pt]
These bounds are sharp.
\end{theorem}
\noindent Next, we find the largest disk centered at $(b,0)$ that is contained in the apple-shaped domain $\varphi(\mathbb{D})$, and the smallest disk centered at $(b,0)$ that contains it, by determining the radius of both disks.
\begin{lemma}\label{lem: disk fitting}
    For $\varphi (z),$ the following results hold: \\[6pt]
1. $\{w:|w-b|<r_b \}\subset \varphi(\mathbb{D}),$ 
where    \begin{equation}
        r_b=\begin{cases}
        b-1/(1+\sin 1),& 1/(1+\sin 1)< b \leq 1/(1-\sin ^2 1);\\[10pt]
        1/(1-\sin 1)-b,& 1/(1-\sin^2 1)\leq b < 1/(1-\sin 1).\\[10pt]
    \end{cases}
    \label{eq:radius for disk inside}\end{equation}
2. $\varphi(\mathbb{D}) \subset \{w:|w-b|<R_b \}, $ where 
\begin{equation}
        R_b=\begin{cases}
        1/(1-\sin 1)-b,& 1/(1+\sin 1)< b \leq 2(1-\cos 1)/(3-2\cos 1 +\cos 2+2 \sin 1-\sin 2);\\[10pt]
        \sqrt{h(\theta_b)},&  2(1-\cos 1)/(3-2\cos 1 +\cos 2+2 \sin 1-\sin 2)\leq b < 1/(1-\sin 1),\\[10pt]
    \end{cases}
    \label{eq:radius for apple inside disk}\end{equation}
   with $\theta_b \in (0,\pi)$ denoting the root of $h'(\theta) = 0,$ where the function $h(\theta)$ is defined as
   \begin{equation}
        \begin{aligned}
            ~h(\theta)&=b^2+\frac{1}{C^2}\big( 1-2\cosh (\sin \theta) \sin (\cos \theta)+\cosh^2(\sin \theta) \sin ^2 (\cos \theta) +\cos^2 (\cos \theta) \sinh^2(\sin \theta)\big)\big.\\ 
               & \qquad ~ \big.+\frac{2b}{C}\big( 1+\cosh (\sin \theta) \sin( \cos \theta) \big).
        \end{aligned}    \label{eq:distance}
        \end{equation}
    \end{lemma}
    \vspace{-1em}
\begin{proof}
With $\varphi(z) = 1/(1-\sin z),$ the boundary values are given by
\[
\varphi(e^{i\theta}) = \frac{1}{C}\Big(1 - \cosh(\sin\theta)\sin(\cos\theta) -
i\cosh(\sin\theta)\sin(\cos\theta)\Big), \qquad -\pi \le \theta \le \pi.
\]
Let $h(\theta)$ denote the squared distance from a boundary point of
${\varphi}(\mathbb{D})$ to $(b,0),$ as defined in \eqref{eq:distance}. As
$h(\theta) = h(-\theta),$ it suffices to consider $\theta \in [0,\pi].$ The graphical behaviour of $h(\theta)$ indicates that it is
monotonically decreasing for $1/(1+\sin 1) < b \le 2(1+\cos 1)/(3+2\cos 1+\cos 2-2\sin 1-\sin 2).$
Consequently, the minimum of $h(\theta)$ on $[0,\pi]$
is attained at $\theta=\pi$. Thus,
\[
r_b = \min_{0 \le \theta \le \pi} \sqrt{h(\theta)} = \sqrt{h(\pi)} = b - \frac{1}{1+\sin 1}.
\]
For the remaining range $2(1+\cos 1)/(3+2\cos 1+\cos 2-2\sin 1-\sin 2) < b < 1/(1-\sin 1),$ we can verify that $h'(0) = h'(\pi) = h'(\theta_b) = 0$ with $\theta_b \in (0,\pi),$ the real root of $h'(\theta)=0.$ As $b_1 < b_2$ implies $\theta_{b_1} < \theta_{b_2},$ the function $h(\theta)$ must increase on $[0,\theta_b]$ and decrease on $[\theta_b,\pi].$ A calculation also gives
\[
h(0)-h(\pi) = 
\frac{4\left(b\sin^3 1-b\sin 1+ \sin{1}\right)}
{(1-\sin^2 1)^2}>0.
\]
Synthesizing these facts, we have\\[4pt]
(i) if $1/(1+\sin 1) < b \le 1/(1-\sin^2 1),$ then $h(\theta)$ attains its minimum at $\theta = \pi,$ so $r_b = b - 1/(1+\sin 1)$;\\[4pt]
(ii) if $1/(1-\sin^2 1) \le b < 1/(1-\sin 1),$ then $h(\theta)$ attains its minimum at $\theta = 0,$ so $r_b = 1/(1-\sin 1) - b.$\\[4pt]
This establishes the first part; the proof of the second part is similar and therefore omitted. 
\end{proof}
\noindent In the next corollary, we determine the smallest disk, centered on the positive real axis, that contains the image domain $\varphi(\mathbb{D}).$
\begin{corollary} 
    \label{smallest disk containing apple}
   Applying part~2 of Lemma~\ref{lem: disk fitting} with $b=b_s\approx 3.06985$, we obtain that the smallest disk containing $\varphi(\mathbb{D})$ is
\[
\{\,w\in\mathbb{C} : |w-b_s|<r_s\,\},\qquad r_s=\sqrt{h(\theta_s)}\approx 3.35046,
\]
where $\theta_s\approx 0.282525$. 
\end{corollary}
\noindent The following theorem determines the radius of convexity of the function $\varphi(z)$, that is, the largest disk $|z|<r_a$ on which $\varphi$ maps onto a convex domain. 
    \begin{theorem}\label{thm: function convexity}
     The function $\varphi (z)=1/(1-\sin z)$ has the radius of convexity given by the least positive root of the equation $1-2r \sec r +r \tan r=0$.
 \end{theorem}
\begin{proof}
For $\varphi(z)$, we intend to find the largest radius $r_a\in(0,1]$ such that
\[
\operatorname{Re}\Bigl(1+\frac{z\varphi''(z)}{\varphi'(z)}\Bigr)>0 \qquad (|z|<r_a).
\]
\noindent
\noindent
\begin{minipage}[t]{0.60\textwidth}
\vspace{0pt}
Put $z=re^{i\theta}$. A direct computation gives
\[
\operatorname{Re}\Bigl(1+\frac{z\varphi''(z)}{\varphi'(z)}\Bigr)=k(r,\theta),
\]
where
\begin{align*}
k(r,\theta)
&=\frac{1}{\cos(2r\cos\theta)+\cosh(2r\sin\theta)}\Bigl(\cos(2r\cos\theta)\\
&\quad+\cosh(2r\sin\theta)+r\cos\theta\bigl(4\cos(r\cos\theta)\cosh(r\sin\theta)\\
&\quad+\sin(2r\cos\theta)\bigr)-2r\sin\theta\bigl(\cosh(r\sin\theta)\\
&\quad+2\sin(r\cos\theta)\bigr)\sinh(r\sin\theta)\Bigr).
\end{align*}
For each fixed $r$, the function $k(r,\theta)$ attains its minimum at $\theta=\pi$, so
\[
\min_{|z|=r}\operatorname{Re}\Bigl(1+\frac{z\varphi''(z)}{\varphi'(z)}\Bigr)=k(r,\pi)=1-2r\sec r+r\tan r=:k(r).
\]
Since $\cos r>0$ on $(0,1]$, $k(r)$ has the same sign as $h(r)=\cos r-2r+r\sin r$. Moreover, $h(0)=1>0$ and 
\end{minipage}%
\hfill%
\begin{minipage}[t]{0.35\textwidth}
\vspace{0pt}
\centering
\captionsetup{hypcap=false}
\includegraphics[width=\linewidth]{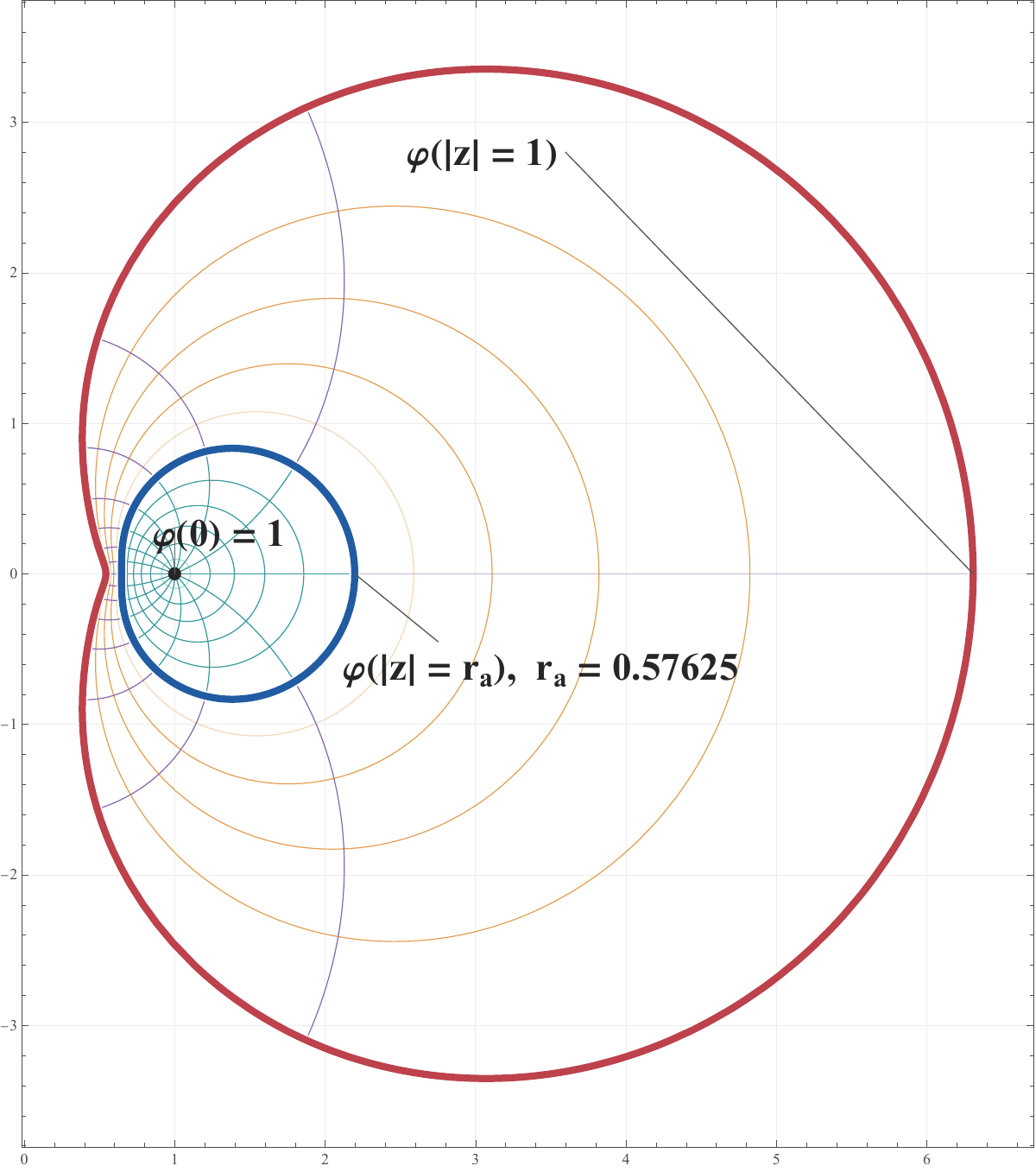}
\captionof{figure}{$\varphi(\mathbb{D})$ and $ \varphi(\mathbb{D}_{r_a})$.}
\label{fig:convex}
\end{minipage}
$h'(r)=r\cos r-2<0$ on $(0,1]$. Hence $h$ is strictly decreasing and has a unique zero in $(0,1]$, namely $r_a\approx 0.57625$.
Thus  $k(r)>0$ for $0<r<r_a$, so
$\operatorname{Re}\bigl(1+z\varphi''(z)/\varphi'(z)\bigr)>0$ for $|z|<r_a$.
Hence $\varphi$ is convex in $|z|<r_a$, as shown in Figure~\ref{fig:convex}.
\end{proof}

\section{Inclusion Relations}
\noindent In this section, we investigate the inclusion relations of the class $\mathcal{S}^*_{\mathfrak{a}}$ with several well-known subclasses of starlike functions. These include the $k-\mathcal{ST}$ class introduced by Kanas and Wiśniowska \emph{et al.} \cite{kanaskstarlike}, characterized by
$\operatorname{Re}\left(zf'(z)/f(z)\right)>k\left|zf'(z)/f(z)-1\right|$; the class $\mathcal{ST}(k,\alpha)$ studied by Kanas \emph{et al.} \cite{kanas2014someclass}, defined by
$\operatorname{Re}\left(zf'(z)/f(z)\right)>k\left|zf'(z)/f(z)-1\right|+\alpha$; the class $\mathcal{ST}_{\rho}(a)$ introduced by Rønning \cite{Ronning1993}, satisfying
$\operatorname{Re}\left(zf'(z)/f(z)\right)+a>\left|zf'(z)/f(z)-a\right|$; the reciprocal starlike class $\mathcal{RS}^*(\alpha)$ investigated by Ravichandran \emph{et al.} \cite{ravichandranreciprocal}, characterized by
$\operatorname{Re}\left(f(z)/zf'(z)\right)>\alpha$; and the class $\mathcal{M}(\beta)$ introduced by Uralegaddi \emph{et al.} \cite{uralegaddi1994}, defined by
$\operatorname{Re}\left(zf'(z)/f(z)\right)<\beta$. We derive sufficient conditions on the corresponding parameters to establish the inclusion of $\mathcal{S}^*_{\mathfrak{a}}$ in these classes.
 \begin{theorem}
 \label{thm: inclusion}
     The class $\mathcal{S}^*_{\mathfrak{a}}$ admits the following inclusion relations:\\[5pt]
         \textnormal{(i)} $\mathcal{S}^*_{\mathfrak{a}} \subset \mathcal{S}^*(\alpha),$ whenever $0 \leq \alpha \leq \alpha_0\approx 0.38645 .$\\[5pt]
          \textnormal{(ii)} $\mathcal{S}^*_{\mathfrak{a}} \subset \mathcal{RS}^*(1/\beta) \subset \mathcal{M}(\beta),$ whenever $\beta \geq 1/(1-\sin 1).$\\[5pt]
          \textnormal{(iii)}  $\mathcal{S}^*_{\mathfrak{a}} \subset \mathcal{SS}^*(\delta),$ whenever $\delta \geq \delta_0\approx 0.80845.$ \\[5pt]
          \textnormal{(iv)} For $k >1$ and $0 \leq \alpha <1,$ the inclusion
$\mathcal{ST}(k,\alpha) \subset \mathcal{S}^*_{\mathfrak{a}}$ holds provided\\[4pt]
\[
k \geq \dfrac{(1-\sin 1)|\alpha-1|+\sqrt{(1-\sin 1)^2|\alpha-1|^2-4\sin 1(\alpha(1-\sin 1)-1)}}{2\sin 1}.
\]
Moreover, $k\text{-}\mathcal{ST}\subset \mathcal{S}^*_{\mathfrak{a}}$ whenever
$k\geq 1/\sin 1.$\\[5pt]
 \textnormal{(v)} $\mathcal{S}_{\mathfrak{a}}^* \subset \mathcal{ST}_{\rho}(a)$ for $a \geq b_{\rho}\approx 1.53133.$
 \end{theorem}
 \begin{proof}
   Parts (i), (ii) and (iii) are direct consequences of Theorem
\ref{thm:function bounds for apple}.\\[4pt]
(iv) When $k>1$, the set $w_{k,\alpha}:=\{w\in\mathbb{C}: \operatorname{Re}(w) > k|w-1|+\alpha\}$
is known to have an elliptical boundary, equivalently given by
\[
\frac{(x-\lambda)^2}{a^2}+\frac{(y-\delta)^2}{b^2}=1,
\]
with center and semi-axes
\[
\lambda=\frac{k^2-\alpha}{k^2-1},\quad \delta=0,\quad 
a=\left|\frac{k(\alpha-1)}{k^2-1}\right|,\quad 
b=\left|\frac{\alpha-1}{\sqrt{k^2-1}}\right|.
\]
The inclusion $\mathcal{ST}(k,\alpha) \subset \mathcal{S}^*_{\mathfrak{a}}$ holds under the 
parameter constraint $\lambda + a < 1/(1-\sin 1).$
Furthermore, by setting $\alpha = 0$ in the derived bound for $k,$ we obtain the special 
case that $k$$-\mathcal{ST} \subset \mathcal{S}^*_{\mathfrak{a}}.$\\[4pt]
(v) As the boundary of $\Omega_{a}:=\{w\in\mathbb{C}:\operatorname{Re}(w)+a>|w-a|\}$
is a parabola, the inclusion $\mathcal{S}_{\mathfrak{a}}^{*}\subset\mathcal{ST}_{\rho}(a)$
holds provided $\operatorname{Re}(w)+a>|w-a|$ for $w=1/(1-\sin z)$, $z\in \mathbb{D}$. With the 
substitution $z=e^{i\theta}$, $0\leq \theta\leq \pi$, this condition 
becomes
\[
Q(\theta):=
\frac{\cos^2(\cos \theta)\sinh^2(\sin \theta)}
{T(\theta)}<    a,
\]
where $T(\theta):=(4-4\sin(\cos \theta) \cosh(\sin \theta))(\cos^2(\cos \theta)\sinh^2(\sin \theta)+(\sin(\cos \theta)\cosh(\sin \theta)-1)^2).$
Given that $Q'(\theta)$ vanishes exclusively at 
$\theta\in\{0,\theta_{0},\pi\}$, where $\theta_{0}\approx 0.577987$, we 
find $\max_{0\leq\theta\leq\pi}T(\theta)=T(\theta_{0})\approx 1.53133$. 
Since $\mathcal{ST}_{\rho}(a_{1})\subset \mathcal{ST}_{\rho}(a_{2})$ for 
$a_{1}<a_{2}$, we conclude that $\mathcal{S}_{\mathfrak{a}}^{*}\subset 
\mathcal{ST}_{\rho}(a)$ holds for all $a\geq b_{\rho}$, where 
$b_{\rho}:=\max_{0\leq\theta\leq\pi}T(\theta)\approx 1.53133$.
 \end{proof}
\begin{figure}[H]
\centering
\begin{minipage}{0.40\textwidth}
\centering
\includegraphics[width=\linewidth]{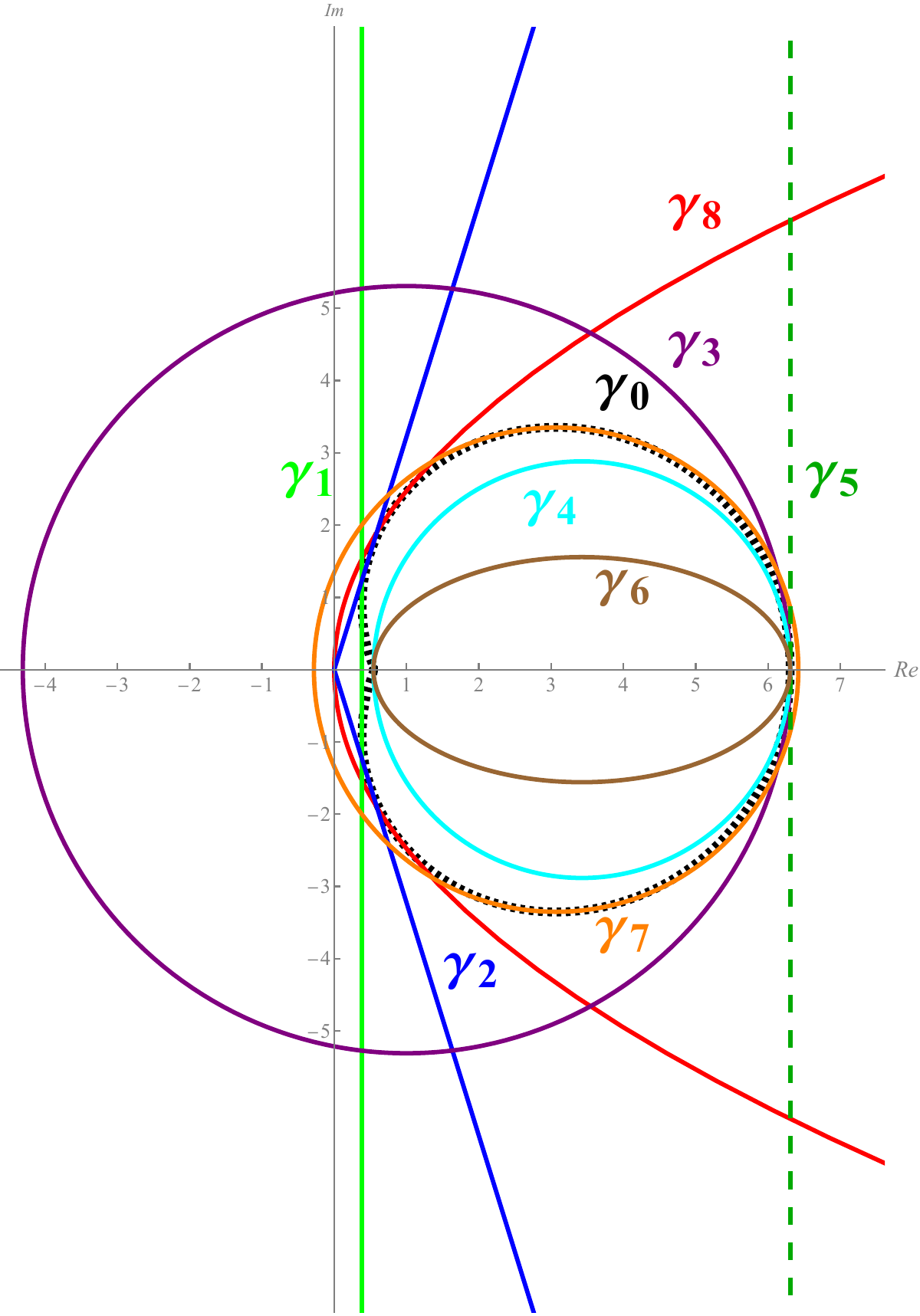}
\end{minipage}
\hfill
\begin{minipage}{0.50\textwidth}
\hspace{0pt}\raggedright
\hspace{22pt}\textbf{Curves}
{\small
\begin{align*}
{\color{black}\gamma_{0}:}\;&
 \varphi(\partial \mathbb{D})=\left|\sin^{-1}\left( \dfrac{w-1}{w}\right)\right|=1,\\
{\color{green!70!black}\gamma_{1}:}\;&
\min\,\bigl(\operatorname{Re}(w)\bigr)\approx0.38645,\\
{\color{blue}\gamma_{2}:}\;&
|\arg(w)|\approx 0.80845\,\frac{\pi}{2},\\
{\color{purple}\gamma_{3}:}\;&
\left|w- 1\right|
=\dfrac{\sin 1}{1-\sin 1},\\
{\color{cyan}\gamma_{4}:}\;&
\left|w-\dfrac{1}{1-\sin^2 1}\right|=\dfrac{\sin 1}{1-\sin^2 1},\\
{\color{green!35!black}\gamma_{5}:}\;&
\max\,\bigl(\operatorname{Re}(w)\bigr)=\frac{1}{1-\sin 1},\\
{\color{brown}\gamma_{6}:}\;&
\operatorname{Re}(w) =\dfrac{1}{1-\sin 1}|w-1|,\\
{\color{orange}\gamma_{7}:}\;&
\left|w- 3.06985\right|
=3.35046,\\
{\color{red}\gamma_{8}:}\;&
|w-1.53133|
=\operatorname{Re}(w)+1.53133.
\end{align*}
}
\end{minipage}
\caption{Various boundary curves depicting the inclusion relations of  $\varphi(\partial \mathbb{D})$.}
\label{fig:inclusionfigure}
\end{figure}
\begin{theorem}\label{thm: generalized janowski inside apple shaped }
Given $-1 \leq B < A \leq 1$, 
$\mathcal{S}^*[A,B] \subset \mathcal{S}^*_{\mathfrak{a}}$ is satisfied 
if at least one of the following holds:\\[6pt]
\textnormal{(i)} $(1-B) \leq (1+\sin 1)(1-A)$ and $(1-\sin 1)(1-B^2)\leq (1-\sin^2 1)(1-AB) \leq (1-B^2),$\\[4pt]
\textnormal{(ii)} $(1-\sin 1)(1+A)\leq (1+B)$ and $(1-B^2)\leq (1-AB)(1-\sin^2 1)\leq (1+\sin 1)(1-B^2).$
\end{theorem}
\begin{proof}
  Take $f\in \mathcal{S}^*[A,B]$, so that $zf'(z)/f(z) \in \mathcal{P}[A,B]$. 
Using Lemma \ref{lem: about cartheodory 1}, we deduce that
\[
\left|\frac{zf'(z)}{f(z)} -\frac{1-AB}{1-B^2}\right|\leq \frac{A-B}{1-B^2},
\]
which represents a disk. To show inclusion, it suffices to verify that the disk above is contained within the disk described by \eqref{eq:radius for disk inside}. Setting $b = (1-AB)/(1-B^2)$ and invoking Lemma~\ref{lem: disk fitting} part 1, we consider the two cases separately. \\
    (i) When $1/(1+\sin 1) < (1-AB)/(1-B^2) \leq 1/(1-\sin^2 1),$ we get the condition 
    \[\frac{A-B}{1-B^2} \leq \dfrac{1-AB}{1-B^2}-\dfrac{1}{1+\sin 1}.\] 
    (ii) Similarly, when $1/(1-\sin^2 1) \leq (1-AB)/(1-B^2) < 1/(1-\sin 1)$, we get
    \[\frac{A-B}{1-B^2} \leq \dfrac{1}{1-\sin 1}-\dfrac{1-AB}{1-B^2}.\]
    This completes the proof.  
\end{proof}
 \section{Some Radius Results}
\noindent  In this segment, we derive the radius $R_{\mathcal{T}_2}(\mathcal{T}_1)$ for various choices of $\mathcal{T}_1$ and $\mathcal{T}_2,$ with one of $\mathcal{T}_1,\mathcal{T}_2$  always taken to be $\mathcal{S}^*_{\mathfrak{a}}.$
\begin{theorem}\label{thm: radius of convexity}
   Suppose $f \in \mathcal{S}^*_{\mathfrak{a}}.$ Then $f\in \mathcal{C}(\alpha)$
holds for $|z|<r_{\alpha},$ where $r_{\alpha}\in(0,1)$ is the smallest
positive root of the equation
    \begin{equation}\label{eq:alpha convex radius}
   (\kappa-\alpha)(1-\sin r)(1-r^2)-r \cosh r= 0\quad (0 \leq \alpha <1),
    \end{equation}
    where $\kappa$ is as defined in Theorem \ref{lem:function bounds for apple}.
\end{theorem}
\begin{proof}
    If $f\in \mathcal{S}^*_{\mathfrak{a}}$, then, for some Schwarz function 
$w(z)$, we have
\[
\frac{zf'(z)}{f(z)}=\frac{1}{1-\sin w(z)}.
\] Consider
    \begin{equation*}
    1+\frac{zf''(z)}{f'(z)}=\frac{1}{1-\sin w(z)}+\frac{z w'(z)\cos w(z)}{1-\sin w(z)},
    \end{equation*}
    then 
    \begin{equation}
    \operatorname{Re}\left( 1+\frac{zf''(z)}{f'(z)}\right)\geq \operatorname{Re} \left( \frac{1}{1-\sin w(z)}\right)-\left| \frac{z w'(z) \cos w(z)}{1-\sin w(z)}\right|.
        \label{eq:convexity_2}
    \end{equation}
   We next find the minimum of the right-hand side in \eqref{eq:convexity_2}, 
under the condition $w(z)=R\,e^{it}$, where $R \leq |z|=r$ and 
$-\pi \leq t \leq \pi$. To obtain the result, we proceed with the following analysis\\
    (a) Using Lemma $\ref{lem:function bounds for apple}$ we get 
    \begin{align*} \operatorname{Re}\left (\frac{1}{1-\sin w(z) }\right )&\geq \frac{1-\cosh(c_1 R)\sin(c_2 R)}{(1-\cosh(c_1R)\sin(c_2R))^2+\cos^2(c_2R)\sinh^2(c_1R)}\notag \\
    & \geq \frac{1-\cosh(c_1r)\sin(c_2r)}{(1-\cosh(c_1r)\sin(c_1r))^2+\cos^2(c_2r)\sinh^2(c_1r)} =\kappa .
   \end{align*}
(b) Consider
\[
|\cos(R\,e^{it})|^2=\cos^2(R \cos t)\cosh^2(R \sin t)+\sin^2(R \cos t)\sin^2(R \sin t)=:\xi(t),
\]
which attains its 
maximum at $t=\pi/2$. Therefore \begin{equation*}
     |\cos(Re^{it})|\leq \cosh R \leq \cosh r.
\end{equation*}
(c) It follows from \cite{nehari1950conformal} that the Schwarz function $w(z)$ satisfies 
\begin{equation*}
|w'(z)|\leq \frac{1-|w(z)|^2}{1-|z|^2}=\frac{1-R^2}{1-|z|^2}\leq \frac{1}{1-|z|^2}.
\end{equation*}
(d) A computation shows that 
\begin{equation*}
\left| \frac{1}{1-\sin (R e^{it})}\right|^2=\frac{1}{(1-\cosh(R \sin t)\sin(R \cos t))^2+\cos^2(R \cos t)\sin^2 (R \sin t)}=:\eta(t)
\end{equation*}
has a maximum at $t=0.$ Therefore 
\begin{equation*}
\left| \frac{1}{1-\sin (R e^{it})}\right| \leq \frac{1}{1-\sin R} \leq \frac{1}{1-\sin r}.
\end{equation*}
Using (a)-(d) in \eqref{eq:convexity_2}, we have  
\begin{align*}
    \operatorname{Re} \left( 1+\frac{zf''(z)}{f'(z)}\right) \geq \kappa - \frac{r \cosh r}{(1-r^2)(1-\sin r )} \geq \alpha 
\end{align*}
for $(1-r^2)(\kappa-\alpha)(1-\sin r)-r \cosh r\geq 0.$ Consequently, the $\mathcal{C}(\alpha)$-radius $r_{\alpha}$ associated 
with the class $\mathcal{S}^*_{\mathfrak{a}}$ is given by the least
positive root of the equation
 \[(\kappa-\alpha)(1-\sin r)(1-r^2)-r \cosh r= 0\quad (0 \leq \alpha <1).\]
 This establishes the desired result.
\end{proof}
\noindent In the following corollary, we state the $\mathcal{C}$-radius of the class $\mathcal{S}^*_{\mathfrak{a}},$ obtained by setting $\alpha=0$ in \eqref{eq:alpha convex radius} and solving for the corresponding root. 
\begin{corollary}
    The convex radius for the class $\mathcal{S}^*_{\mathfrak{a}}$ is the least positive root of the equation 
    \[\kappa(1-\sin r)(1-r^2)-r \cosh r= 0.\]
\end{corollary}
\begin{theorem}
    Let $f\in \mathcal{S}^*_{\mathfrak{a}}.$ Then the following assertions are valid:
    \begin{enumerate}[\textnormal{(\roman*)}]
        \item  If $0.38645\approx \alpha_0\leq \alpha <1,$ then $f \in \mathcal{S}^*(\alpha)$ in the disk $|z|\leq r_{\alpha},$ where $r_{\alpha}$ denotes the root of the equation
        \begin{equation*}1-\cosh(c_1r)\sin(c_2r)=\alpha((1-\cosh(c_1r)\sin(c_2r))^2  +\cos^2(c_1r)\sinh^2(c_2r)),\end{equation*}
        where $c_1\approx 0.903812$ and $c_2\approx 0.42793.$
        \item If $ 1 < \beta \leq 1/(1-\sin 1),$ then $f \in \mathcal{RS}^*(1/\beta)$  in the disk $|z|\leq r_{\beta},$ where 
        \[r_{\beta}=\sin^{-1} \left( \frac{\beta-1}{\beta}\right).\]
    Further, $f\in \mathcal{M}(\beta)$ in the disk $|z|\leq r_{\beta}.$
    \item $f\in \mathcal{SS}^*(\delta)$ ($0 < \delta \leq 1$) in the disk $|z|\leq r_{\delta},$ where 
        \[r_{\delta}=\sqrt{\pi^2+ (\sinh^{-1}(\tan \pi \delta /2))^2}.\]
    \end{enumerate}
\end{theorem}
\begin{proof}
        (i) For $f\in \mathcal{S}^*_{\mathfrak{a}},$
$zf'(z)/f(z) \prec 1/(1-\sin z)$ holds. Invoking Theorem
\ref{lem:function bounds for apple} yields
$\operatorname{Re}\left(zf'(z)/f(z) \right) > \alpha,$ whenever
       \begin{equation} \frac{1-\cosh(c_1r)\sin(c_2r)}{(1-\cosh(c_1r)\sin(c_1r))^2+\cos^2(c_2r)\sinh^2(c_1r)}>\alpha
       \label{eq: radius of S alpha}
       \end{equation}
       with $c_1 \approx 0.903812$ and $c_2\approx0.42793.$
    \noindent Here \eqref{eq: radius of S alpha} will hold for the root of the equation
        \begin{align*}1-\cosh(c_1r)\sin(c_2r)&=\alpha((1-\cosh(c_1r)\sin(c_2r))^2  +\cos^2(c_2r)\sinh^2(c_1r)).\end{align*}
       (ii) Similarly, by using Theorem \ref{lem:function bounds for apple}  \[\operatorname{Re}\frac{f(z)}{zf'(z)} > \frac{1}{\beta},\quad  \text{whenever}\quad 1-\sin r > \frac{1}{\beta}. \]
       The inequality holds for $r \leq \sin^{-1} \left( (\beta-1)/\beta\right).$\\
       (iii) If $f\in \mathcal{S}^*_{\mathfrak{a}},$ then $f \in \mathcal{SS}^*(\delta)$ on
$|z|  \leq r,$ provided
\[
\left| \arg \frac{1}{1-\sin (re^{i \theta})}\right|< \frac{\delta \pi}{2},
\]
or equivalently, $|\arg (1-\sin (r e^{i \theta}))| < \delta \pi/2.$ Taking the
function $\tilde{\varphi}(z)$ from \eqref{eq:extremal apple} with
$z_0=\pi + i \sinh^{-1}(\tan \pi \delta /2),$ we have
$|z_0| =\sqrt{\pi^2+ (\sinh^{-1}(\tan \pi \delta /2))^2}$ and    
       \begin{align*}
           \left|\arg \frac{z_0 \tilde{\varphi }'(z_0)}{\tilde{\varphi }(z_0)} \right|&=\left| \arg \frac{1}{1-\sin z} \right|_{z=z_0}\\
           &=|\arg (1-\sin (z_0))|\\
           &=|\arg (1-\sin (\pi + i \sinh^{-1}(\tan \pi \delta /2)))|\\
           &= |\arg (1+ i \sinh(\sinh^{-1}(\tan \pi \delta /2)))|\\
           & = |\arg (1+i \tan(\pi \delta /2))|\\
           & =|\tan^{-1} (\tan (\pi \delta /2)) |\\
           & = \pi \delta /2.
       \end{align*}
    This completes the proof.
\end{proof}
\begin{theorem}\label{thm: phi inside apple}
   The $\mathcal{S}^*_{\mathfrak{a}}$-radius for the classes $\mathcal{S}^*_L,$ $\mathcal{S}^*_{\tau},$  $\mathcal{S}^*_{\rho},$ and $\mathcal{S}^*_{SG}$ respectively are:
   \begin{enumerate}[\textnormal{(\roman*)}]
       \item $R_{\mathcal{S}^*_{\mathfrak{a}}}(\mathcal{S}^*_L)=\dfrac{\sin 1(~2+\sin 1)}{(1+\sin 1)^2}.$
        \item $R_{\mathcal{S}^*_{\mathfrak{a}}}(\mathcal{S}^*_{\tau})=\tan \left(\dfrac{\sin 1}{1+\sin 1} \right).$
        \item $R_{\mathcal{S}^*_{\mathfrak{a}}}(\mathcal{S}^*_{\rho})=\sinh\left(\dfrac{\sin 1}{1+\sin 1} \right).$
        \item $R_{\mathcal{S}^*_{\mathfrak{a}}}(\mathcal{S}^*_{SG})=\log (1+2\sin 1).$
   \end{enumerate}
   The results are sharp.
\end{theorem}
\begin{proof}
    (i) Let $f\in \mathcal{S}^*_L.$ Then, $\dfrac{zf'(z)}{f(z)} \prec \sqrt{1+z}.$ Taking $|z|=r,$ we deduce
    \[\left|\frac{zf'(z)}{f(z)} -1\right|\leq 1-\sqrt{1-r} \leq \frac{\sin1}{1+\sin 1},\]
    which holds for $r\leq \sin 1(~2+\sin 1)/(1+\sin 1)^2 = : R_{\mathcal{S}^*_{\mathfrak{a}}}(\mathcal{S}^*_L).$ 
To validate the bound, consider
\[
\tilde{f}_1(z) = \frac{4z\,e^{2(\sqrt{1+z}-1)}}{(\sqrt{1+z}+1)^2}.
\]
This function lies in $\mathcal{S}_L^*$, since 
$z\tilde{f}_1'(z)/\tilde{f}_1(z) = \sqrt{1+z}$ holds identically. Plugging in $z = -R_{\mathcal{S}_{\mathfrak{a}}^*}(\mathcal{S}_L^*)$, we find
\[
\frac{z\tilde{f}_1'(z)}{\tilde{f}_1(z)} = \frac{1}{1+\sin 1},
\]
which coincides with the boundary value, proving sharpness.\\
 (ii) Let $f\in \mathcal{S}^*_{\tau}.$ Then, $\dfrac{zf'(z)}{f(z)} \prec 1+\arctan z.$ Taking $|z|=r,$ we deduce 
    \[\left|\frac{zf'(z)}{f(z)} -1\right|\leq \arctan r \leq \frac{\sin 1}{1+\sin 1},\]
    which is valid for $r\leq \tan \left(\sin 1/(1+\sin 1) \right) =:R_{\mathcal{S}^*_{\mathfrak{a}}}(\mathcal{S}^*_{\tau}).$  To validate the bound, consider
\[
\tilde{f}_2(z)=z\exp \left( \int_{0}^{z}\frac{\arctan t}{t}dt \right).
\]
This function belongs to $\mathcal{S}^*_{\tau}$, since $z\tilde{f}_1'(z)/\tilde{f}_1(z) = 1+\arctan z$ holds identically. Plugging in $z = -R_{\mathcal{S}^*_{\mathfrak{a}}}(\mathcal{S}^*_{\tau})$, we find
$z\tilde{f'}_2(z)/\tilde{f}_2(z) = 1/(1+\sin 1),$
which coincides with the boundary value, proving sharpness.\\
    (iii) Let $f\in \mathcal{S}^*_{\rho}.$ Then, $\dfrac{zf'(z)}{f(z)} \prec 1+\sinh^{-1}z.$ Taking $|z|=r,$ we deduce
    \[\left|\frac{zf'(z)}{f(z)} -1\right|\leq \sinh^{-1}r \leq \frac{\sin 1}{1+\sin 1},\]
    which holds for $r\leq \sinh\left(\sin 1/(1+\sin 1) \right) =: R_{\mathcal{S}^*_{\mathfrak{a}}}(\mathcal{S}^*_{\rho})$. 
    To validate the bound, consider
\[
\tilde{f}_3(z)=z\exp \left( \int_{0}^{z}\frac{\sinh^{-1}t}{t}dt \right).
\]
This function belongs to $\mathcal{S}^*_{\rho}$, since $z\tilde{f}_3'(z)/\tilde{f}_3(z) = 1+\sinh^{-1}z$ holds identically. Plugging in $z = -R_{\mathcal{S}^*_{\mathfrak{a}}}(\mathcal{S}^*_{\rho})$, we find
$z\tilde{f'}_3(z)/\tilde{f}_3(z) = 1/(1+\sin 1),$
which coincides with the boundary value, proving sharpness.\\
    (iv) Let $f\in \mathcal{S}^*_{SG}.$ Then $\dfrac{zf'(z)}{f(z)} \prec \dfrac{2}{1+e^{-z}}.$ Taking $|z|=r,$ we deduce
    \[\left|\frac{zf'(z)}{f(z)} -1\right|\leq \frac{e^r-1}{e^r+1} \leq \frac{\sin 1}{1+\sin 1},\]
    which holds for $r\leq \log (1+2\sin 1) =: R_{\mathcal{S}^*_{\mathfrak{a}}}(\mathcal{S}^*_{SG}).$ 
    To validate the bound, consider
\[
\tilde{f}_4(z)=z\exp \left( \int_{0}^{z}\frac{1-e^{-t}}{t(1+e^{-t})}dt \right).
\]
This function belongs to $\mathcal{S}^*_{SG}$, since $z\tilde{f}_4'(z)/\tilde{f}_4(z) = 2/(1+e^{-z})$ holds identically. Plugging in $z = R_{\mathcal{S}^*_{\mathfrak{a}}}(\mathcal{S}^*_{SG})$, we find
$z\tilde{f'}_4(z)/\tilde{f}_4(z) = 1/(1+\sin 1),$
which coincides with the boundary value, proving sharpness.
    \end{proof}
\begin{theorem}\label{thm: apple inside phi}
    The radius of $\mathcal{S}^*_{\mathfrak{a}}$ for the classes $\mathcal{S}^*_{L},$ $\mathcal{S}^*_{C},$ $\mathcal{S}^*_e,$ $\mathcal{S}^*_{\tau},$ $\triangle^*,$  $\mathcal{S}^*_{\rho},$ $\mathcal{S}^*_{s},$ and $\mathcal{S}^*_{SG}$ respectively are as follows: 
     \begin{enumerate}
     [\textnormal{(\roman*)}]
       \item $R_{\mathcal{S}^*_L}(\mathcal{S}^*_{\mathfrak{a}})=\sin^{-1}\left(\dfrac{\sqrt{2}-1}{\sqrt{2}} \right).$
       \item $R_{\mathcal{S}^*_C}(\mathcal{S}^*_{\mathfrak{a}})=\sin^{-1}\left(\dfrac{2}{5}\right).$
       \item $R_{\mathcal{S}^*_e}(\mathcal{S}^*_{\mathfrak{a}})=\sin^{-1}\left(\dfrac{e-1}{2e-1}\right).$
        \item $R_{\mathcal{S}^*_{\tau}}(\mathcal{S}^*_{\mathfrak{a}})=\sin^{-1}\left(\dfrac{\pi}{\pi+4 }\right).$
        \item $R_{\triangle^*}(\mathcal{S}^*_{\mathfrak{a}})= \sin^{-1}\left(\dfrac{\sqrt{2}}{1+\sqrt{2} }\right).$
        \item $R_{\mathcal{S}^*_{\rho}}(\mathcal{S}^*_{\mathfrak{a}})=\sin^{-1} \left(\dfrac{\sinh^{-1} 1}{1+\sinh^{-1} 1 }\right).$
        \item $R_{\mathcal{S}^*_s}(\mathcal{S}^*_{\mathfrak{a}})=\sin^{-1} \left(\dfrac{\sin 1}{1+\sin 1 }\right).$
        \item $R_{\mathcal{S}^*_{SG}}(\mathcal{S}^*_{\mathfrak{a}})=\sin^{-1} \left(\dfrac{e-1}{2e }\right).$
   \end{enumerate}
   The estimates are sharp.
\end{theorem}
\begin{proof}
\begin{figure}[ht]
\centering
\begin{subfigure}{0.32\textwidth}
\centering
\includegraphics[width=\linewidth]{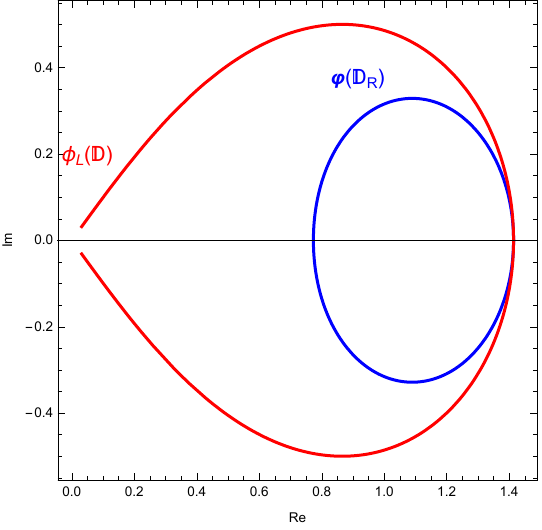}
\caption{${\varphi}(\mathbb{D}_{r}) \subset \phi_L(\mathbb{D})$ with \\ 
$r=R_{\mathcal{S}^*_L}(\mathcal{S}^*_{\mathfrak{a}}).$}
\end{subfigure}
\hfill
\begin{subfigure}{0.32\textwidth}
\centering
\includegraphics[width=\linewidth]{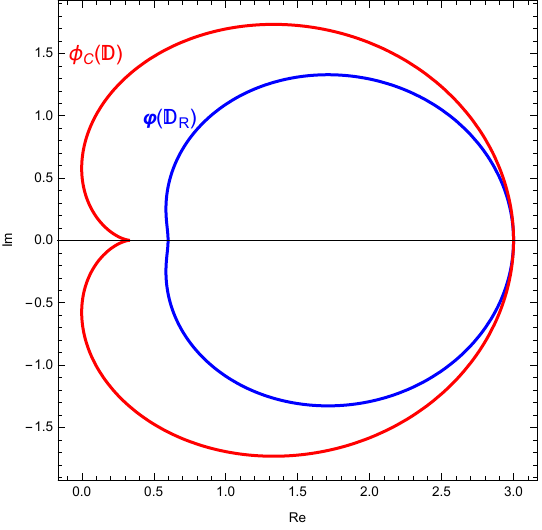}
\caption{${\varphi}(\mathbb{D}_{r}) \subset \phi_C(\mathbb{D})$ with \\ 
$ r=R_{\mathcal{S}^*_C}(\mathcal{S}^*_{\mathfrak{a}}).$}
\end{subfigure}
\hfill
\begin{subfigure}{0.32\textwidth}
\centering
\includegraphics[width=\linewidth]{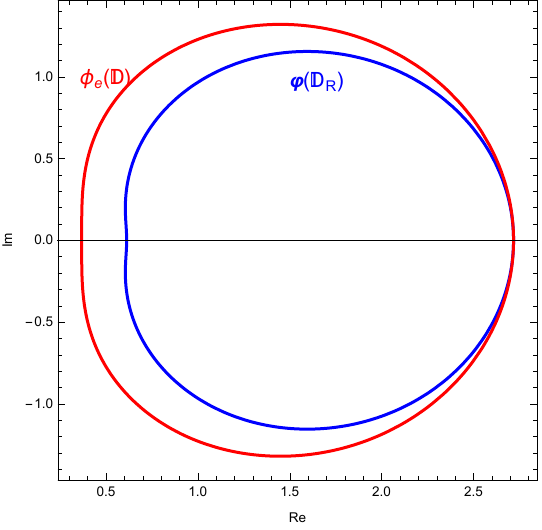}
\caption{${\varphi}(\mathbb{D}_{r}) \subset \phi_e(\mathbb{D})$ with \\ 
$ r=R_{\mathcal{S}^*_e}(\mathcal{S}^*_{\mathfrak{a}}).$}
\end{subfigure}

\vspace{0.5cm}

\begin{subfigure}{0.32\textwidth}
\centering
\includegraphics[width=\linewidth]{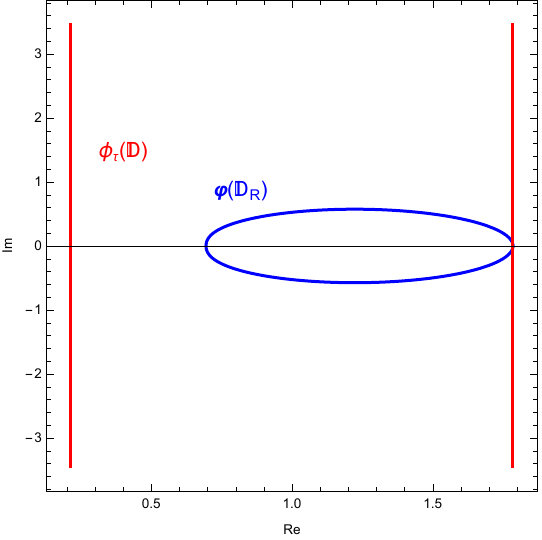}
\caption{${\varphi}(\mathbb{D}_{r}) \subset \phi_{\tau}(\mathbb{D})$ with \\ 
$ r=R_{\mathcal{S}^*_{\tau}}(\mathcal{S}^*_{\mathfrak{a}}).$}
\end{subfigure}
\hfill
\begin{subfigure}{0.32\textwidth}
\centering
\includegraphics[width=\linewidth]{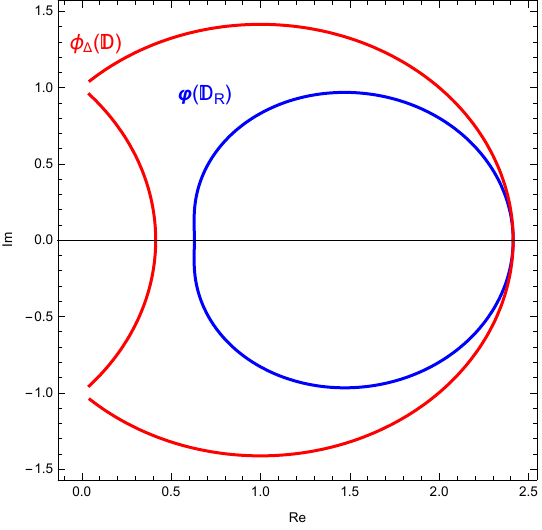}
\caption{${\varphi}(\mathbb{D}_{r}) \subset \phi_{\triangle^*}(\mathbb{D})$ with \\ 
$ r=R_{\triangle^*}(\mathcal{S}^*_{\mathfrak{a}}).$}
\end{subfigure}
\hfill
\begin{subfigure}{0.32\textwidth}
\centering
\includegraphics[width=\linewidth]{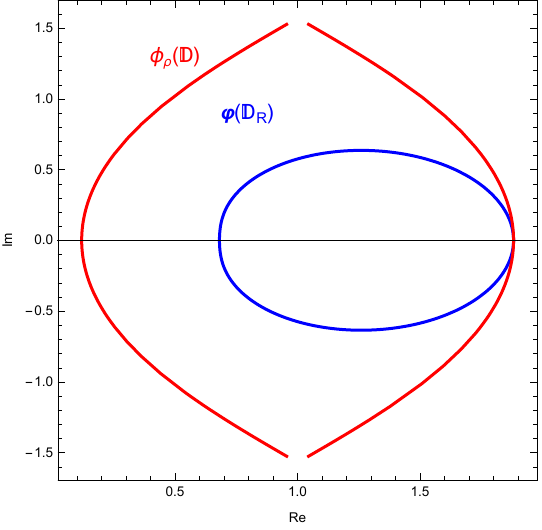}
\caption{${\varphi}(\mathbb{D}_{r}) \subset \phi_{\rho}(\mathbb{D})$ with \\ 
$ r=R_{\mathcal{S}^*_{\rho}}(\mathcal{S}^*_{\mathfrak{a}}).$}
\end{subfigure}
\centering
\begin{subfigure}{0.32\textwidth}
\centering
\includegraphics[width=\linewidth]{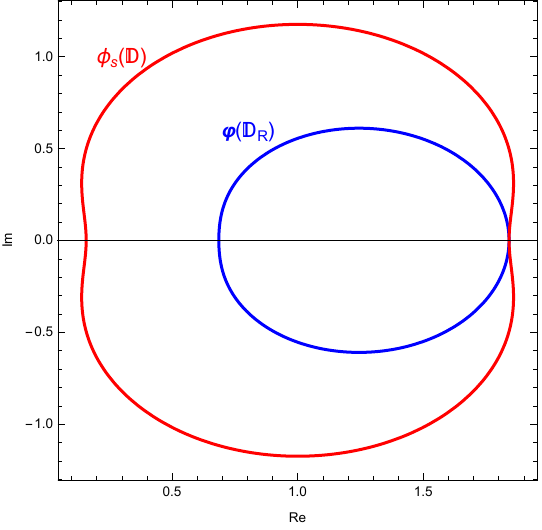}
\caption{${\varphi}(\mathbb{D}_{r}) \subset \phi_s(\mathbb{D})$ with \\ 
$ r=R_{\mathcal{S}^*_s}(\mathcal{S}^*_{\mathfrak{a}}).$}
\end{subfigure}
\centering
\begin{subfigure}{0.32\textwidth}
\centering
\includegraphics[width=\linewidth]{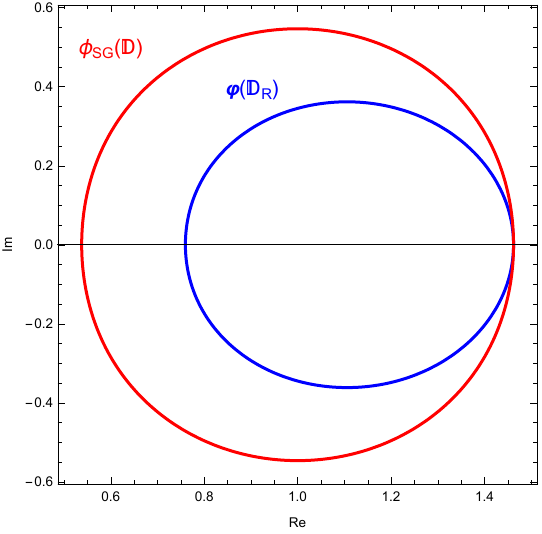}
\caption{${\varphi}(\mathbb{D}_{r}) \subset \phi_{SG}(\mathbb{D})$ with \\ 
$ r=R_{\mathcal{S}^*_{SG}}(\mathcal{S}^*_{\mathfrak{a}}).$}
\end{subfigure}
\caption{}
\label{fig:class containment in others}
\end{figure}
Since $f \in \mathcal{S}^*_{\mathfrak{a}}$, we have 
$zf'(z)/f(z) \prec 1/(1-\sin z)$.\\
   (i) As established in \cite{sokol1996lemniscateradius}, the disk associated 
with $\sqrt{1+z}$, centered at $1$, has radius $\sqrt{2}-1$. Thus, for 
$|z|=r$, we have
\[
\left|\frac{zf'(z)}{f(z)} - 1\right| \leq \frac{\sin r}{1-\sin r} \leq \sqrt{2}-1,
\]
valid for $r \leq \sin^{-1}\left( (\sqrt{2}-1)/\sqrt{2} \right) 
=: R_{\mathcal{S}^*_L}\left(\mathcal{S}^*_{\mathfrak{a}}\right)$.\\
   (ii) Since the disk centered at $1$ corresponding to $1+(4/3)z+(2/3)z^2$ has radius 
$2/3$ \cite{sharma2016starlikecardiodbypolynomial}, thus 
for $|z|=r$, we obtain
\[
\left|\frac{zf'(z)}{f(z)} -1\right|\leq \frac{\sin r}{1-\sin r} \leq \frac{2}{3},
\]
where the bound holds for $r \leq\sin^{-1}(2/5) =:R_{\mathcal{S}^*_{C}}(\mathcal{S}^*_{\mathfrak{a}})$.\\
   (iii) Since the disk centered at $1$ corresponding to $e^z$ has radius 
$1-1/e$ \cite{mendiratta2015exponentialsubclass}, thus 
for $|z|=r$, we obtain
\[
\left|\frac{zf'(z)}{f(z)} -1\right|\leq \frac{\sin r}{1-\sin r} \leq 1-\frac{1}{e},
\]
where the bound holds for $r\leq\sin^{-1}((e-1)/(2e-1)) =:R_{\mathcal{S}^*_{e}}(\mathcal{S}^*_{\mathfrak{a}}).$\\
   \medskip
   (iv) According to \cite{kumar2025stripsubclass}, functions related to 
$1+\arctan z$ correspond to a disk centered at $1$ with radius $\pi/4$. 
Consequently, if $|z|=r$, then
\[
\left|\frac{zf'(z)}{f(z)} -1\right|\leq \frac{\sin r}{1-\sin r} \leq \frac{\pi}{4},
\]
which holds true for $r\leq\sin^{-1}(\pi/(\pi+4 )) =:R_{\mathcal{S}^*_{\tau}}(\mathcal{S}^*_{\mathfrak{a}})$.\\
   \medskip
   (v) As established in \cite{raina2015some}, the disk associated 
with $z+\sqrt{1+z^2}$, centered at $1$, has radius $\sqrt{2}$. Consequently, if $|z|=r$, then
\[
\left|\frac{zf'(z)}{f(z)} -1\right|\leq \frac{\sin r}{1-\sin r} \leq \sqrt{2},
\]
valid for $r\leq\sin^{-1}\left(\sqrt{2}/(1+\sqrt{2})\right)=:R_{\triangle^*}(\mathcal{S}^*_{\mathfrak{a}}).$\\
   \medskip
   (vi) As established in \cite{kumar2020petalstarlike}, the disk associated 
with $1+\sinh^{-1} z$, centered at $1$, has radius $\sinh^{-1} 1$. Thus, for 
$|z|=r$, we obtain
\[
\left|\frac{zf'(z)}{f(z)} -1\right|\leq \frac{\sin r}{1-\sin r} \leq \sinh^{-1} 1,
\]
valid for $r\leq\sin^{-1} \left(\sinh^{-1}(1)/(1+\sinh^{-1}(1))\right) =:R_{\mathcal{S}^*_{\rho}}(\mathcal{S}^*_{\mathfrak{a}}).$\\
    (vii) We observe that the disk associated 
with $1+\sin z$, centered at $1$, has radius $\sin 1$ \cite{cho2019sinefunctionradius}. Consequently, if $|z|=r$, then
\[
\left|\frac{zf'(z)}{f(z)} -1\right|\leq \frac{\sin r}{1-\sin r} \leq \sin 1
\]
valid for $r\leq\sin^{-1} \left(\sin 1/(1+\sin 1)\right) =:R_{\mathcal{S}^*_{s}}(\mathcal{S}^*_{\mathfrak{a}}).$\\
 (viii) We observe that the disk associated 
with $2/(1+e^{-z})$, centered at $1$, has radius equal to ${(e-1)}/{(e+1)}$ \cite{goel2020certainsigmoid}. Consequently, if $|z|=r$, then
\[
\left|\frac{zf'(z)}{f(z)} -1\right|\leq \frac{\sin r}{1-\sin r} \leq \frac{e-1}{e+1}
\]
valid for $r\leq \sin^{-1} \left((e-1)/2e \right) =:R_{\mathcal{S}^*_{SG}}(\mathcal{S}^*_{\mathfrak{a}}).$\\
   The sharpness of the results are verified via graphs presented in Figure \ref{fig:class containment in others}.
\end{proof}
\noindent For our next results, we require the following class, together with some of its known properties. Consider
\[
\mathcal{P}_n[A,B] \coloneqq \left\{ p(z) = 1 + \sum_{k=n}^{\infty} c_k z^k : p(z) \prec \dfrac{1+Az}{1+Bz}, -1 \leq A < B \leq 1 \right\},
\]
and denote $\mathcal{P}_n(\alpha) \coloneqq \mathcal{P}_n[1-2\alpha,-1]$ and $\mathcal{P}_n \coloneqq \mathcal{P}_n(0),$ where $0 \le \alpha < 1.$
    \begin{lemma}\textnormal{\cite{shah1972univalence}}
    \label{lem: about cartheodory 1}
For $p \in \mathcal{P}_n(\alpha),$ we have
\begin{equation*}
\left| \frac{z p'(z)}{p(z)} \right| \leq \frac{2(1-\alpha) n r^n}{(1-r^n) (1+(1-2\alpha) r^n)}, \quad (|z|=r).
\end{equation*}
\end{lemma}
\begin{lemma}\textnormal{\cite{ravichandran1997radius}}
\label{lem: about caratheodory 2}
For $p \in \mathcal{P}_n[A, B],$ we have
\begin{equation*}
\left|p(z)- \frac{1 - A B r^{2n}}{1 - B^2 r^{2n}} \right| \leq \frac{(A-B) r^n}{1 - B^2 r^{2n}}, \quad (|z|=r).
\end{equation*}
Especially, for $p \in \mathcal{P}_n(\alpha),$ we have
\begin{equation*}
\left| p(z) - \frac{1+(1-2\alpha) r^{2n}}{1-r^{2n}}\right| \leq \frac{2(1-\alpha) r^n}{1-r^{2n}}, \quad (|z|=r).
\end{equation*}
\end{lemma}
\noindent The following Theorems~\ref{thm: S*an}, \ref{thm: RSAB} and \ref{thm: Mnbeta}, specialize our results to some well-known subclasses. For $f \in \mathcal{A}_n,$ setting $p(z) = zf'(z)/f(z)$ reduces the class $\mathcal{P}_n[A,B]$ to the class $\mathcal{S}^*_n[A,B].$ We further define
\[
\mathcal{S}^*_{\mathfrak{a},n} \coloneqq \mathcal{A}_n \cap \mathcal{S}^*_{\mathfrak{a}}\quad \text{and}\quad \mathcal{M}_n(\beta):=\mathcal{A}_n \cup \mathcal{M}(\beta).
\]
Among such subclasses of $\mathcal{A}_n,$ Ali \emph{et al.} \cite{Ali} investigated the class 
$\mathcal{S}_n \coloneqq \{f \in \mathcal{A}_n : f(z)/z \in \mathcal{P}_n\}$.

\begin{theorem}\label{thm: S*an}
       The sharp $\mathcal{S}^*_{\mathfrak{a},n}$-radius for the class $\mathcal{S}_n$ is given by
       \[R_{\mathcal{S}^*_{\mathfrak{a},n}}(\mathcal{S}_n)=\left(\sqrt{n^2(1+\csc 1)^2+1}-n(1+\csc 1)\right)^{1/n}.\]
\end{theorem}
\begin{proof}
    We define a function $g(z)=f(z)/z \in \mathcal{P}_n$ on $\mathbb{D}$, where $f\in \mathcal{S}_n$. Then applying Lemma \ref{lem: about cartheodory 1}, we obtain
    \[\left|\frac{zf'(z)}{f(z)}-1 \right|=\left| \frac{zg'(z)}{g(z)}\right|\leq \frac{2nr^n}{1-r^{2n}}.\]
Substituting $b=1$ in Lemma \ref{lem: disk fitting}(1) shows that 
$zf'/f$ maps $|z|\leq r$ into the disk $|w-1|\leq \sin 1/(1+\sin 1)$, 
on the condition that
\[
\frac{2nr^n}{1-r^{2n}} \leq \frac{\sin 1}{1+\sin 1}.
\]
Accordingly, the least positive root in $(0,1)$ of the equation 
$(\sin 1)r^{2n}+2n(1+\sin 1)r^n-\sin 1=0$ yields the sharp 
$\mathcal{S}^*_{\mathfrak{a},n}$-radius of $\mathcal{S}_n$. Sharpness is 
established via $h_0(z)=z(1+z^n)/(1-z^n)\in S_n$. Evaluating at 
$z=R_{\mathcal{S}^*_{\mathfrak{a},n}}(\mathcal{S}_n)$ gives
\[
\frac{zh_0'(z)}{h_0(z)}-1=\frac{2nr^n}{1-z^{2n}}=\frac{\sin 1}{1+\sin 1}.
\]
Therefore, $h_0$ ensures the sharpness of the result.
\end{proof}
 \begin{theorem}\label{thm: RSAB}
   The $\mathcal{S}^*_{\mathfrak{a},n}$-radius of the class $\mathcal{S}^*_n[A,B]$ is given by
   \begin{enumerate}[\textnormal{(\roman*)}]
       \item  $R_{\mathcal{S}^*_{\mathfrak{a},n}}(\mathcal{S}^*_n[A,B])=\min \left\{ 1,\left( \dfrac{\sin 1}{A(1+\sin 1)-B } \right)^{1/n}\right\},$ where $0 \leq B < A \leq 1.$
       \item $R_{\mathcal{S}^*_{\mathfrak{a},n}}(\mathcal{S}^*[A,B])=\begin{cases}
           R_1, & \text{if}~R_1 \leq r_1\\
           R_2, & \text{if}~ R_1 > r_1
       \end{cases}$
when $-1 \leq B < 0 \leq A \leq 1,$ where  $R_1:=R_{\mathcal{S}^*_{\mathfrak{a},n}}(\mathcal{S}^*_n[A,B])$ is as defined in part \textnormal{(i)}, \[R_2=\min \left\{ 1, \left(\dfrac{\sin 1}{B-A(1-\sin 1)}\right)^{1/n}\right\}\] and \[r_1=\left( \dfrac{\sin^2 1}{(B^2-AB(1-\sin^2 1))}\right)^{1/2n}.\]
For the specific class $\mathcal{S}^*$, this reduces to 
$R_{\mathcal{S}^*_{\mathfrak{a}}}(\mathcal{S}^*)=\sin 1/(2+\sin 1)$.

   \end{enumerate} 
\end{theorem}
\begin{proof}
   Let $f\in \mathcal{S}^*_n[A,B].$ Using Lemma \ref{lem: about caratheodory 2}, we get 
      \begin{equation}
      \label{eq: S*nAB lemma equation}
          \left|\frac{zf'(z)}{f(z)}-\frac{1-AB r^{2n}}{1-B^2 r^{2n}} \right| \leq \frac{(A-B)r^{2n}}{1-B^2r^{2n}}.\end{equation}
      (i) Under the assumption $0 \leq B < A \leq 1$, we have 
$a=(1-ABr^{2n})/(1-B^2r^{2n})\leq 1$. Combining Lemma 
\ref{lem: disk fitting} with \eqref{eq: S*nAB lemma equation} then 
shows that $f\in \mathcal{S}^*_{a,n}$ provided that
\[
\frac{1}{1+\sin 1} \leq \frac{1-ABr^{2n}-(A-B)r^n}{1-B^2 r^{2n}},
\]
which simplifies to $r \leq \left( \sin 1/(A(1+\sin 1)-B)\right)^{1/n}$.
      The sharpness of this bound can be demonstrated using the function
      \begin{equation}f_0(z)=\begin{cases}
          z(1+Bz^n)^{\frac{A-B}{nB}} & B \neq 0,\\
          z\exp(\frac{Az^n}{n}) & B=0.
      \end{cases}
      \label{eq: sharp function for SnAB}\end{equation}\\
      (ii) Given the constraint $-1 \leq B < 0 < A \leq 1,$ we have $a =(1-ABr^{2n})/(1-B^2 r^{2n}) \geq 1.$ 
      We begin by assuming $R_1 \leq r_1.$ Under this assumption, the inequality $r \leq r_1$ is equivalent to
$a \leq 1/(1-\sin^2 1).$
       Furthermore, by applying Lemma \ref{lem: disk fitting} , we conclude  $f \in \mathcal{S}^*_{\mathfrak{a},n}$ on the disk $|z| \leq r$ whenever 
      \[\frac{1}{1+\sin 1} \leq \frac{1-ABr^{2n}}{1-B^2 r^{2n}}-\frac{(A-B)r^n}{1-B^2r^{2n}}.\]
This relation holds for $r \leq R_1$. We now suppose $R_1 > r_1$. 
Under this hypothesis, $r \geq r_1$ occurs if and only if 
$a \geq 1/(1-\sin^2 1)$; consequently, $r \geq R_1$ implies 
$a \geq 1/(1-\sin^2 1)$. Moreover, applying Lemma 
\ref{lem: disk fitting}, we see $f\in \mathcal{S}^*_{\mathfrak{a},n}$ 
for $|z| \leq r$ given that
\[
\frac{1-ABr^{2n}}{1-B^2 r^{2n}}+\frac{(A-B)r^n}{1-B^2r^{2n}}\leq \frac{1}{1-\sin 1},
\]
a condition that holds for $r \leq R_2$. The sharpness of this estimate is achieved by the function $f_0(z)$, 
given in \eqref{eq: sharp function for SnAB}.
\end{proof}
 \begin{theorem}\label{thm: Mnbeta}
     The $\mathcal{S}^*_{\mathfrak{a},n}$-radius of the class $\mathcal{M}_n(\beta),$ ($\beta >1$) is given by 
     \[R_{\mathcal{S}^*_{\mathfrak{a},n}}(\mathcal{M}_n(\beta))=\left( \frac{\sin 1}{2(\beta(1+\sin 1)- 1)-\sin 1}\right)^{1/n}.\]
 \end{theorem}
 \begin{proof}
   If $f\in \mathcal{M}_n(\beta)$, then 
$zf'(z)/f(z) \prec (1+(2\beta-1)z)/(1+z)$; invoking Lemma 
\ref{lem: about caratheodory 2}, we deduce
\[
\left|\frac{zf'(z)}{f(z)}-\frac{1+(1-2\beta)r^{2n}}{1-r^{2n}} \right|\leq \frac{(\beta-1)2r^n}{1-r^{2n}}.
\]
 We have $(1+(1-2\beta)r^{2n})/(1-r^{2n})<1$ for $\beta>1.$ It follows from Lemma \ref{lem: disk fitting} that 
$f\in \mathcal{S}^*_{\mathfrak{a},n}$ for $|z|<r$, given
\[
\frac{1}{1+\sin 1} \leq \frac{1+(1-2\beta)r^{2n}}{1-r^{2n}}-\frac{(\beta-1)2r^n}{1-r^{2n}},
\]
valid for 
$r\leq\left( \sin 1/(2(\beta(1+\sin 1)-1)-\sin 1)\right)^{1/n}=: R_{\mathcal{S}^*_{\mathfrak{a},n}}(\mathcal{M}_n(\beta))$ The sharpness of the result holds for 
$m_0(z):=z(1-z^n)^{-2(1-\beta)/n}.$
This completes the proof.
 \end{proof}
 \medskip
\noindent Several special classes, studied by Ali \emph{et al.} 
\cite{Ali2013radius}, are defined as follows:
 \[\mathcal{F}_1\coloneqq\left\{f\in \mathcal{A}_n : \operatorname{Re}\frac{f(z)}{g(z)}>0\,\,\text{and}\,\,\,\operatorname{Re}\frac{g(z)}{z}\geq 0,\,\,g\in \mathcal{A}_n\right\},\]
 \[\mathcal{F}_2\coloneqq\left\{f\in \mathcal{A}_n :\operatorname{Re}\frac{f(z)}{g(z)}>0 \,\, \text{and}\,\, \operatorname{Re} \frac{g(z)}{z}>\frac{1}{2}, \,g \in \mathcal{A}_n\right\},\] and 
 \[\mathcal{F}_3\coloneqq \left\{f\in \mathcal{A}_n : \left|\frac{f(z)}{g(z)}-1 \right|<1\,\,\, \text{and}\,\,\, \operatorname{Re}\frac{g(z)}{z}>0,\, g\in \mathcal{A}_n\right\}.\]
 \begin{theorem}\label{thm: F1,F2,F3,F4}
     For functions in the classes $\mathcal{F}_1,$ $\mathcal{F}_2,$ and $\mathcal{F}_3$ the sharp $\mathcal{S}^*_{\mathfrak{a},n}$-radius respectively
     \begin{enumerate}[\textnormal{(\roman*)}]
     \item $R_{\mathcal{S}^*_{\mathfrak{a},n}}(\mathcal{F}_1)=\left(\dfrac{\sin 1}{\sqrt{4n^2(1+\sin 1)^2+\sin^2 1}+2n (1+\sin 1)} \right)^{1/n}.$
    \item $R_{\mathcal{S}^*_{\mathfrak{a},n}}(\mathcal{F}_2)=\left(\dfrac{2 \sin 1}{\sqrt{9n^2(1+\sin 1)^2+4 \sin 1(n(1+\sin 1)+\sin 1)}+3n (1+\sin 1)} \right)^{1/n}.$
    \item $R_{\mathcal{S}^*_{\mathfrak{a},n}}(\mathcal{F}_3)=R_{\mathcal{S}^*_{\mathfrak{a},n}}(\mathcal{F}_2).$
    \end{enumerate}
 \end{theorem}
 \begin{proof}
     (i) 
Take $f \in \mathcal{F}_1$, and set $s(z) := f(z)/g(z)$, 
$d(z) := g(z)/z$ on $\mathbb{D}$, so that $s,d \in \mathcal{P}_n$. 
Since $f(z) = zd(z)s(z)$, using Lemma 
\ref{lem: distance from 1 to the boundary for |z|=r}, we get 
\[
\left| \frac{zf'(z)}{f(z)}-1\right| \leq \frac{4nr^n}{1-r^{2n}} \leq \frac{\sin 1}{1+\sin 1},
\]
which holds whenever
\[
r \leq \left(\dfrac{\sin 1}{\sqrt{4n^2(1+\sin 1)^2+\sin^2 1}+2n (1+\sin 1)} \right)^{1/n}=: R_{\mathcal{S}^*_{\mathfrak{a},n}}(\mathcal{F}_1).
\]
Take $f_1(z)=z(1+z^n)^2/(1-z^n)^{2}$ and $g_1(z)=z(1+z^n)/(1-z^n)$. 
As $\operatorname{Re}(f_1(z)/g_1(z)) > 0$ and $\operatorname{Re}(g_1(z)/z) > 0$ 
hold, it follows that $f_1 \in \mathcal{F}_1$. Sharpness is then 
verified by substituting $z = R_{S_n^*}(\mathcal{F}_1)e^{i\pi/n}$ 
into $f_1(z)$.\\
(ii) Let $f \in \mathcal{F}_2$, and define $s,d : \mathbb{D} \to \mathbb{C}$ 
by $s(z) = f(z)/g(z)$ and $d(z) = g(z)/z$. It follows that 
$s \in \mathcal{P}_n(1/2)$ and $d \in \mathcal{P}_n$. Since 
$f(z) = zd(z)s(z)$, an application of Lemma 
\ref{lem: distance from 1 to the boundary for |z|=r} yields
\[
\left| \frac{zf'(z)}{f(z)}-1\right| \leq \dfrac{2n r^n}{1-r^{2n}}+\dfrac{n r^n}{1-r^n} \leq\frac{nr^{2n}+3nr^n}{1-r^{2n}} \leq \frac{\sin 1}{1+\sin 1},
\]
provided that
\[
r \leq \left( \dfrac{2 \sin 1}{\sqrt{9n^2(1+\sin 1)^2+4 \sin 1(n(1+\sin 1)+\sin 1)}+3n (1+\sin 1)} \right)^{1/n}=: R_{\mathcal{S}^*_{\mathfrak{a},n}}(\mathcal{F}_2).
\]
We conclude that $f\in \mathcal{S}^*_{\mathfrak{a},n}$ for 
$r \leq R_{\mathcal{S}^*_{\mathfrak{a},n}}(\mathcal{F}_2)$. To verify 
sharpness, take $f_2(z)=z(1+z^n)/(1-z^n)^{2}$ and $g_2(z)=z/(1-z^n)$; 
as $\operatorname{Re}(g_2(z)/z)>1/2$ and 
$\operatorname{Re}(f_2(z)/g_2(z))>0$, we have $f_2\in \mathcal{F}_2$, 
and at $z=R_{\mathcal{S}^*_{\mathfrak{a},n}}(\mathcal{F}_2)$,
\[
\frac{zf'_2(z)}{f_2(z)}-1=\frac{nz^{2n}+3nz^n }{1-z^{2n}}=\frac{\sin 1}{1+\sin 1},
\]
confirming that the bound is sharp.\\
        (iii) Given $f \in \mathcal{F}_3$, we define $s, d: \mathbb{D} \to \mathbb{C}$ by $s(z) = g(z)/f(z)$ and $d(z) = g(z)/z$, from which $d \in \mathcal{P}_n$. It is readily verified that $\operatorname{Re}(s(z)) > 1/2$ implies $|1/s(z) - 1| < 1$, and consequently $s \in \mathcal{P}_n(1/2)$. 
        Using Lemma \ref{lem: distance from 1 to the boundary for |z|=r} and $f(z)=zd(z)/s(z),$ we obtain
         \[\left| \frac{zf'(z)}{f(z)}-1\right| \leq \frac{nz^{2n}+3nz^n }{1-r^{2n}} \leq \frac{\sin 1}{1+\sin 1}.\]
        The proof then proceeds analogously to part (ii). Sharpness of the result is confirmed by the functions 
$f_3(z)=z(1+z^n)^2(1-z^n)^{-1}$ and $g_3(z)=z(1+z^n)(1-z^n)^{-1}$. 
With these choices of $f_3$ and $g_3$, we observe that
\[
\operatorname{Re}\left(\frac{g_3(z)}{f_3(z)} \right)=\operatorname{Re}\left( \frac{1}{1+z^n}\right)>\frac{1}{2}\quad \text{and}\quad \operatorname{Re}\left( \frac{g_3(z)}{z}\right)=\operatorname{Re}\left( \frac{1+z^n}{1-z^n} \right)>0,
\]
and hence $f_3\in \mathcal{F}_3$. Furthermore, at 
$z=R_{\mathcal{S}^*_{\mathfrak{a},n}}(\mathcal{F}_3)e^{i\pi/n}$, it 
follows that
\[
\left|\frac{zf'_3(z)}{f_3(z)}-1\right|=\left|\frac{3nz^n-nz^{2n}}{1-z^{2n}}\right|=\frac{\sin 1}{1+\sin 1}.
\]
         Hence, the result is sharp.
 \end{proof}
\noindent In the following example, we determine the admissible bounds on $c_k$ and $c$ for which 
the functions $f(z)=z+c_kz^k$ and 
$f(z)=z/(1-cz)^2$, respectively, belong to 
$\mathcal{S}^*_{\mathfrak a}$.
\begin{example}\label{thm: bounds of an,b}

\begin{enumerate}[\textnormal{(\roman*)}]
    \item For $c\in\mathbb{C}$ and $k\in \mathbb{N}$, $f(z)=z+a_k z^k \in \mathcal{S}^*_{\mathfrak{a}}$ if and only if 
         \[|a_k|\leq \frac{\sin 1}{k(1+\sin 1)-1}.\]
         \item For $c\in\mathbb{C}$, $f(z)=z/(1-cz)^2 \in \mathcal{S}^*_{\mathfrak{a}}$ if and only if 
         \[|c|  \leq \frac{\sin 1}{2-\sin {1}}.\]
\end{enumerate}    
 \end{example}
 \begin{proof}
(i) Let $f(z)=z+a_kz^k$. It follows that $w(z)=zf'(z)/f(z)$ maps $\mathbb{D}$ onto
\begin{equation}
\label{eq:coefficient related disk}
\left| w-\frac{1-k|a_k|^2}{1-|a_k|^2}\right| < \frac{(k-1)|a_k|}{1-|a_k|^2}.
\end{equation}
          Since $\mathcal{S}^*_{\mathfrak{a}} \subset \mathcal{S}^*,$ for $f(z)\in \mathcal{S}^*_{\mathfrak{a}},$ we have $|a_k|\leq 1/k.$  
         Therefore $(1-k|a_k|^2)/(1-|a_k|^2)<1$ and hence by Lemma \ref{lem: disk fitting}, the disk in \eqref{eq:coefficient related disk} will be contained in ${\varphi}(\mathbb{D}),$ provided
         \[\frac{1}{1+\sin 1}\leq \frac{1-k|a_k|^2}{1-|a_k|^2}-\frac{(k-1)|a_k|}{1-|a_k|^2},\]
         which is equivalent to $(k(1+\sin 1)-1)|a_k|^2+(k-1)(1+\sin 1)|a_k|-\sin 1\leq 0.$ Hence, $|a_k| \leq \sin 1/(k(1+\sin 1)-1).$\\
         (ii) Consider $f(z) = z/(1-cz)^2$, so that $w(z) = zf'(z)/f(z) = (1+cz)/(1-cz)$. 
A simple calculation shows that $w(z)$ maps $\mathbb{D}$ onto 
the disk
\begin{equation}
\label{eq:coefficient related disk in part (ii)}           
\left|w-\frac{1+|c|^2}{1-|c|^2} \right|\leq \frac{2|c|}{1-|c|^2}.
\end{equation}
       We observe that the center of the disk in \eqref{eq:coefficient related disk in part (ii)} satisfies $ (1+|c|^2)/(1-|c|^2)\geq 1.$ Therefore, by Lemma \ref{lem: disk fitting}, we obtain 
         \[\frac{1+|c|}{1-|c|}\leq \frac{1}{1-\sin 1},\]
         which gives $|c|\leq \sin 1/(2-\sin 1).$
    \end{proof}
 \section{Radius Result for a Product Function}
\noindent Wang \cite{Wangtiltedcaratheodoryclass} introduced and studied the tilted
Carath\'{e}odory function class
\[
\mathcal{P}_{\gamma}\coloneqq \{p\in \mathcal{A}_0:\operatorname{Re}(e^{i \gamma}p(z))>0 \},\quad \gamma \in (-\pi/2,\pi/2).
\]
 Furthermore, Cho \emph{et al.}
\cite{cho2019convolution} considered the class
\[
\mathcal{S}_{\gamma}=\{f\in \mathcal{A}: f(z)/z \in \mathcal{P}_{\gamma}\},
\]
and derived radius estimates ensuring that the product function
$G(z)=g(z)\,h(z)/z,$ with $g,h\in \mathcal{S}_{\gamma},$ belongs to various
subclasses of starlike functions. More recently, Kumar and Mundalia
\cite{sivaprasadkumar2025productfunction} extended this framework by
introducing an additional parameter $\mu \in [-1,1]$ and studying the class
\[
\mathcal{S}_{\gamma,\mu}=\{f\in \mathcal{A}:(1-z)^{1+\mu} f(z)/z \in \mathcal{P}_{\gamma}\},
\]
obtaining the radius at which the product function
$H(z)=(1-z)^{1+\mu}h_1(z)h_2(z)/z,$ with $h_1,h_2\in \mathcal{S}_{\gamma,\mu},$
falls into different subclasses of starlike functions. Inspired by this line
of work, we determine the sharp radius for which the product function
$H(z)$ lies inside
$\mathcal{S}^*_{\mathfrak{a}}.$ To establish this radius estimate, we will utilize the following lemma:
\begin{lemma}[{\cite[Theorem 6, p.~678]{Wangtiltedcaratheodoryclass}}]
    \label{lem:product function lemma}
    Let $p\in \mathcal{P}_{\gamma}$ with $\gamma\in (-\pi/2,\pi/2).$ Then 
    \[\left|\frac{zp'(z)}{p(z)}\right| \leq M(\gamma,|z|),\]
    where 
    \[M(\gamma,r)\coloneqq \begin{cases}
        \dfrac{2r \cos \gamma}{1+r^2-2r |\sin \gamma|}& r <|\tan(\gamma/2)|,\\
        \dfrac{2r}{1-r^2} & r \geq |\tan (\gamma/2)|.
    \end{cases}\]
    The equality holds for some point $z_0=re^{i \theta},$ $0 <r<1,$ if and only if $p(z)=p_{\gamma}(x\,z),$ where $x=e^{i(\tau-\theta)}$ with $\tau$ satisfying
    \[\begin{cases}
        \tau=\gamma +\pi/2 & r< -\tan (\gamma/2),\\
        \tau =\gamma-\pi/2& r < \tan(\gamma/2),\\
        \sin(\tau-\gamma)=\left(\dfrac{1+r^2}{r^2-1} \right) \sin \gamma & r \geq |\tan (\gamma/2)|.
    \end{cases}\]
\end{lemma}
\begin{theorem}\label{thm: product function thm 1}
Let $H(z)=(1-z)^{1+\mu}h_1(z)h_2(z)/z$, where $h_1,h_2\in\mathcal S_{\gamma,\mu}$, $\mu\in[-1,1]$, and $\gamma\in(-\pi/2,\pi/2)$. If $|z|=r<\min\{r_0(\mu),R\}$, then $H\in\mathcal S^*_{\mathfrak a}$, where
\[
r_0(\mu)=\sqrt{\frac{\sin 1}{1+\mu(1-\sin 1)}}
\]
and $R$ is given by
\begin{equation*}
R=\begin{cases}
r_1(\mu) & r<|\tan(\gamma/2)|,\\
r_2(\mu) & r\geq|\tan(\gamma/2)|,
\end{cases}
\end{equation*}
with $r_1(\mu)$ and $r_2(\mu)$ denoting the least positive roots of $M_{1,\gamma,\mu}(r)=0$ and $M_{2,\mu}(r)=0$, respectively, where
\begin{align*}
M_{1,\gamma,\mu}(r)&=(\sin 1-r(\mu(1-\sin 1)+1))(1+r^2-2r|\sin\gamma|)-4r(1-r)(1-\sin 1)\cos\gamma,\\
M_{2,\mu}(r)&=(1+\mu(1-\sin 1))r^2+(\mu+5)(1-\sin 1)r-\sin 1.
\end{align*}
The result is sharp.
\end{theorem}

\begin{proof}
    Suppose $h_1,h_2 \in \mathcal{S}_{\gamma,\mu}.$ By definition of this class, there must exist $p_1,p_2\in \mathcal{P}_{\gamma}$ for which $p_1(z)=(1-z)^{1+\mu}h_1(z)/z$ and $p_2(z)=(1-z)^{1+\mu}h_2(z)/z.$ Introduce the auxiliary function $H(z)=z(1-z)^{-(1+\mu)} p_1(z)p_2(z)$; taking its logarithmic derivative produces
    \begin{equation*}
        \frac{zH'(z)}{H(z)}=\frac{1+\mu z}{1-z}+\frac{zp_1'(z)}{p_1(z)}+\frac{zp_2'(z)}{p_2(z)}.
    \end{equation*}    
    Evaluating this on the circle $|z|=r<1$ and invoking Lemma \ref{lem:product function lemma}, we arrive at the bound
    \begin{equation*}
        \left|\frac{zH'(z)}{H(z)}-\frac{1+\mu r^2}{1-r^2} \right| \leq \frac{(1+\mu)r}{1-r^2}+2 M(\gamma,r).
    \end{equation*}
    Note that the quantity $(1+\mu r^2)/(1-r^2) \geq 1$ throughout $-1 \leq \mu \leq 1.$ Consequently, Lemma \ref{lem: disk fitting} ensures  $H\in \mathcal{S}^*_{\mathfrak{a}}$ whenever
    \[\frac{1+\mu r^2}{1-r^2}\leq \frac{1}{1-\sin 1} \quad \implies \quad r \leq \sqrt{\frac{\sin 1}{\mu (1-\sin 1)+1}}=r_0(\mu)\]
    holds in conjunction with
    \begin{equation}
        \label{eq:M(gamma,r)+(1+mu)r/1-r^2}
        \frac{(1+\mu)r}{1-r^2}+2 M(\gamma,r)\leq \frac{1}{1-\sin 1}-\frac{1+\mu r^2}{1-r^2}.
    \end{equation}
    Inserting the estimate from Lemma \ref{lem:product function lemma} into \eqref{eq:M(gamma,r)+(1+mu)r/1-r^2}, two cases emerge.\\
    When $r <|\tan(\gamma/2)|,$ the condition becomes
    \[(\sin 1-r(\mu(1-\sin 1)+1))(1+r^2-2r|\sin\gamma|)-4r(1-r)(1-\sin 1)\cos\gamma \geq 0,\]
    whereas for $r \geq |\tan (\gamma/2)|,$ it simplifies to
    \[(1+\mu(1-\sin 1))r^2+(\mu+5)(1-\sin 1)r-\sin 1 \leq 0.\]
    We establish sharpness via the function $H_0(z) = (1-z)^{1+\mu}h_1(z)h_2(z)/z$, where $h_1(z) = h_2(z) = z(1+e^{-2i\gamma}xz)/[(1-z)^{1+\mu}(1-xz)]$. Since $(1-z)^{1+\mu}h_1(z)/z = p_1(xz)$ and $(1-z)^{1+\mu}h_2(z)/z = p_2(xz)$ both belong to $\mathcal{P}_{\gamma}$, Lemma \ref{lem:product function lemma} implies that equality holds for $H_0(z)$ at the point $z_0 = re^{i\theta}$, for a suitable choice of $0 < r < 1$, with $x = e^{i(\tau-\theta)}$.
\end{proof}
\section{Conclusion}
\noindent The shape of the Ma-Minda function plays a fundamental role
in determining the geometric characteristics of the associated
subclasses of starlike functions, leading to the emergence of
numerous classes with diverse geometric properties. In this work,
we establish a comprehensive collection of radius results for
$\mathcal{S}^*_{\mathfrak{a}}$, examining its geometric relationships
with several well-known Ma-Minda classes. The sharpness of the
obtained results is demonstrated through suitable extremal
functions and graphical representations. These findings extend existing theory and furnish explicit criteria 
for determining membership in geometric subclasses.


\begin{thebibliography}{99}
\bibitem{Ali2013radius}
Ali, R.M., Jain, N.K., Ravichandran, V.:
On the Radius Constants for Classes of Analytic Functions.
Bull. Malays. Math. Sci. Soc. \textbf{36}(1), 23-38 (2013).

\bibitem{Ali}
Ali, R.M., Ravichandran, V., Seenivasagan, N.: Sufficient conditions for Janowski starlikeness. Int. J.
Math. Math. Sci. \textbf{2007}, Art. ID 62925 (2007).
\url{https://doi.org/10.1155/2007/62925}


\bibitem{kumar2020petalstarlike}
Arora, K., Kumar, S.S.:
Starlike functions associated with a petal shaped domain.
Bull. Korean Math. Soc. \textbf{59}(4), 993-1010 (2020).\url{ https://doi.org/10.4134/BKMS.b210602}
\bibitem{cho2019convolution}
Cho, N.E., Kumar, S., Kumar, V., Ravichandran, V.:
Convolution and radius problems of analytic functions associated with the tilted Carath\'{e}odory functions.
Math. Commun. \textbf{24}(2), 165-179 (2019).

\bibitem{cho2019sinefunctionradius}
Cho, N.E., Kumar, V., Kumar, S.S., Ravichandran, V.:
Radius problems for starlike functions associated with the sine function.
Bull. Iranian Math. Soc. \textbf{45}(1), 213-232 (2019).
\url{https://doi.org/10.1007/s41980-018-0127-5}

\bibitem{goel2020certainsigmoid}
Goel, P., Kumar, S.S.:
Certain class of starlike functions associated with modified sigmoid function.
Bull. Malays. Math. Sci. Soc. \textbf{43}(1), 957-991 (2020).
\url{https://doi.org/10.1007/s40840-019-00784-y}
\bibitem{JanowskiAB}
Janowski, W.:
Some extremal problems for certain families of analytic functions.
Ann. Polon. Math. \textbf{28}, 297-326  (1973).

\bibitem{kanas2014someclass}
Kanas, S., R\u{a}ducanu, D.:
Some class of analytic functions related to conic domains.
Math. Slovaca. \textbf{64}(5)  1183-1196 (2014).
\url{https://doi.org/10.2478/s12175-014-0268-9}

\bibitem{kanaskstarlike}
Kanas, S., Wi\'{s}niowska, A.: Conic regions and k-uniform convexity. J. Comput. Appl. Math. \textbf{105}(1–2),
327–336 (1999).
\url{https://doi.org/10.1016/S0377-0427(99)00018-7}

\bibitem{kamaljeet2021cardioid}
Kumar, S.S., Kamaljeet, G.:
A Cardioid domain and starlike functions. Anal. Math. Phys. \textbf{11}(54) (2021).
\url{https://doi.org/10.1007/s13324-021-00483-7}

\bibitem{sivaprasadkumar2025productfunction}
Kumar, S.S., Mundalia, M.:
On sharp radius estimates for $S^*$ and a product function. Math. Slovaca. \textbf{75}(2) (2025).
\url{https://doi.org/10.1515/ms-2025-0022}

\bibitem{kumar2025stripsubclass}
Kumar, S.S., Verma, N.:
On a subclass of starlike functions associated with a strip domain.
Ukr. Math. J. \textbf{76}(12), (2025).
\url{https://doi.org/10.1007/s11253-025-02434-y}

\bibitem{ma1992unified}
Ma, W., Minda, D.:
A unified treatment of some special classes of univalent functions.
 Proc. Conf. Complex Analysis (1992).

\bibitem{mendiratta2015exponentialsubclass}
Mendiratta, R., Nagpal, S., Ravichandran, V.:
On a subclass of strongly starlike functions associated with exponential function.
Bull. Malays. Math. Sci. Soc. \textbf{38}(1), 365-386 (2015).
\url{https://doi.org/10.1007/s40840-014-0026-8}

\bibitem{nehari1950conformal}
Nehari, Z.:
Conformal mapping of open Riemann surfaces.
Trans. Amer. Math. Soc. \textbf{68}(2), 258-277 (1950).

\bibitem{raina2015some}
Raina, R.K., Sok\'{o}{\l}, J.:
Some properties related to a certain class of starlike functions.
C. R. Math. \textbf{353}(11), 973-978 (2015).
\url{https://doi.org/10.1016/j.crma.2015.09.011}

\bibitem{ravichandranreciprocal}
Ravichandran, V., Kumar, S.S.: Argument estimate for starlike functions of reciprocal order. Southeast
Asian Bull. Math. \textbf{35}(5), 837–843 (2011).

\bibitem{ravichandran1997radius}
Ravichandran, V., R{\o}nning, F., Shanmugam, T.N.:
Radius of convexity and radius of starlikeness for some classes of analytic functions.
Complex Var. Theory Appl. \textbf{33}(1-4), 265-280 (1997).
\url{https://doi.org/10.1080/17476939708815027}
\bibitem{Robertson1936}
Robertson, M.~S.: 
On the theory of univalent functions.
Ann. of Math. \textbf{37} (1936), 374-408.
\url{https://doi.org/10.2307/1968451}

\bibitem{Ronning1993}
R{\o}nning, F.:
 Uniformly convex functions and a corresponding class of starlike functions. Proc. Amer. Math. Soc. \textbf {118}(1), 189-196 (1993).
\url{https://doi.org/10.2307/2160026}
\bibitem{shah1972univalence}
Shah, G.M.: On the univalence of some analytic functions. Pacific J. Math. \textbf{43}, 239-250 (1972).\url{ https://doi.org/10.2140/pjm.1972.43.239}
\bibitem{sharma2016starlikecardiodbypolynomial}
Sharma, K., Jain, N.K., Ravichandran, V.:
Starlike functions associated with a cardioid.
Afr. Mat. \textbf{27}(5), 923-939 (2016).\url{ https://doi.org/10.1007/s13370-015-0387-7}


\bibitem{sokol1996lemniscateradius}
Sok\'{o}{\l}, J., Stankiewicz, J.:
Radius of convexity of some subclasses of strongly starlike functions.
Zesz. Nauk. Politech. Rzeszow. Mat. \textbf{19}, 101-105 (1996).

\bibitem{Stankiewicz1965}
Stankiewicz, J.:
Quelques problèmes extrémaux dans les classes des fonctions
$\alpha$-angulairement étoilées.
Ann. Univ. Mariae Curie-Skłodowska Sect. A \textbf{20}, 59-75 (1966).

\bibitem{uralegaddi1994}
Uralegaddi, B.A., Ganigi, M.D., Sarangi, S.M.: 
 Univalent functions with positive coefficients. Tamkang
J. Math. \textbf{25}(3), 225–230 (1994).\url{ https://doi.org/10.5556/j.tkjm.25.1994.4448}
\bibitem{Wangtiltedcaratheodoryclass}
Wang, L.M.:
The tilted Carath\'{e}odory class and its applications.
J. Korean Math. Soc. \textbf{49}(4), 671-686 (2012).\url{https://doi.org/10.4134/JKMS.2012.49.4.671}
\end{thebibliography}
\end{document}